\documentclass[11pt]{article}
\usepackage{latexsym,bm}
\usepackage{mathrsfs}
\usepackage{amsmath,amsthm}
\usepackage{graphicx}
\usepackage{amssymb}
\usepackage{CJK}
\usepackage{enumitem}
\usepackage{color}
\usepackage{graphicx}
\usepackage{tikz}
\usepackage{cite}
\usepackage{array}
\usepackage{stfloats}
\usepackage[colorlinks,
            linkcolor=blue,       
            anchorcolor=blue, 
            citecolor=blue,        
            ]{hyperref}
\usepackage{caption}
\usepackage{epstopdf}
\usepackage{upgreek}

\theoremstyle{plain}
\newtheorem{theorem}{Theorem}[section]
\newtheorem{lemma}[theorem]{Lemma}
\newtheorem{proposition}[theorem]{Proposition}
\newtheorem{corollary}[theorem]{Corollary}

\newtheorem{observation}[theorem]{Observation}
\theoremstyle{definition}
\newtheorem{definition}[theorem]{Definition}
\theoremstyle{remark}

\newcommand{\cF}{\mathcal{F}}

\newcommand{\eps}{\varepsilon}
\newcommand{\BoxProd}{\mathbin{\square}}

\DeclareGraphicsExtensions{.eps,.eps.gz}
\usepackage[top=2.5cm,bottom=2.5cm,left=2.8cm,right=2.2cm]{geometry}
\normalsize \rm
\allowdisplaybreaks[4]
\makeatletter
\@addtoreset{equation}{section}
\makeatother

 \usepackage{indentfirst}
\begin{document}
\begin{CJK}{GBK}{song}
\newcommand{\song}{\CJKfamily{song}}    
\newcommand{\fs}{\CJKfamily{fs}}        
\newcommand{\kai}{\CJKfamily{kai}}     
\newcommand{\hei}{\CJKfamily{hei}}      
\newcommand{\li}{\CJKfamily{li}}        
\renewcommand\figurename{Fig.}

\begin{center}
{{\huge Hamiltonicity of generalized Pell graphs and the connectivity of four classes of partial cubes}} \\[18pt]
{\Large Zhaoman Huang, Yan-Ting Xie, \footnotetext{*Corresponding author.\\ E-mail address: shjxu@lzu.edu.cn (S.-J. Xu).} Shou-Jun Xu$^{*}$ }\\[6pt]
{ \footnotesize  $^{1}$ School of Mathematics and Statistics, Gansu Center for Applied Mathematics, Lanzhou University, Lanzhou, Gansu 730000, China}
\end{center}
\vspace{1mm}
\begin{abstract}
Numerous recursively defined graph families have been introduced as generalizations of Fibonacci cubes. Hamiltonicity and connectivity are two of the most widely studied properties of these graph families. In 2023, Ir\v{s}i\v{c}, Klav\v{z}ar, and Tan introduced generalized Pell graphs $\Pi_{n,k}$ for $n\geq0$ and $k\geq2$ and posed two open problems concerning their Hamiltonicity and their vertex and edge connectivity. We resolve the first problem by proving that $\Pi_{n,k}$ is Hamiltonian if and only if $n\geq3$ and its order is even. To address the second problem in a more general setting, we introduce the notion of an asymmetric matched sum, obtained by joining two graphs with disjoint vertex sets using a matching that saturates one of them, and establish general bounds on its vertex connectivity. This provides a unified approach to determining the vertex and edge connectivities of four families of recursively defined graphs: generalized Pell graphs $\Pi_{n,k}$ and Munarini graphs $M_{n,k}$ with $k\geq2$, metallic cubes $\Pi_n^{a}$ with $a\geq2$, and Horadam cubes $\Pi_n^{a,b}$ with $a\geq2$ and $b\geq1$. All these graphs are partial cubes, i.e., isometric subgraphs of hypercubes. For each of these families, we prove that, for $n\geq1$, the vertex (edge) connectivity equals the minimum degree.
\end{abstract}

\section{Introduction}\label{sec:introduction}

The hypercubes \(Q_n\) are among the most classical and useful families of graphs in discrete mathematics. Their vertices are binary strings of length \(n\), and two vertices are adjacent when the corresponding strings differ in exactly one coordinate. This simple description gives rise to a rich recursive structure and explains why hypercubes have played an important role in the study of interconnection networks. However, \(Q_n\) always has a number of vertices that is a power of two, which is often too restrictive in applications. This limitation has motivated the study of smaller graphs based on strings that retain part of the recursive and metric structure of hypercubes.

A prominent example is the Fibonacci cube \(\Gamma_n\), introduced by Hsu \cite{H1993} in 1993. Its vertices are the binary strings of length \(n\) with no two consecutive 1s, and two vertices are adjacent if they differ in exactly one coordinate. Fibonacci cubes retain many useful properties of hypercubes while their orders are determined by the Fibonacci sequence; their structure and numerous variants have been studied extensively (see, e.g., \cite{K2013,EKM2023}). The Fibonacci sequence is defined by \(F_n=F_{n-1}+F_{n-2}\) for \(n\ge 2\), with initial values \(F_0=0\) and \(F_1=1\). It has been studied extensively for its rich mathematical properties and applications \cite{D2011,K2018}. Several generalizations of the Fibonacci sequence exist; one is the \(k\)-Fibonacci sequence, defined by Falc\'{o}n and Plaza \cite{FP2007} for a positive integer \(k\) as
\[
F_{n,k}=kF_{n-1,k}+F_{n-2,k}
\]
for \(n\ge2\), with initial values \(F_{0,k}=0\) and \(F_{1,k}=1\). The Fibonacci and Pell sequences correspond to \(k=1\) and \(k=2\), respectively. For further discussion of this sequence, we refer the reader to \cite{FP2007b, FP2008a, FP2008b, FP2009a, FP2009b}.

Munarini \cite{M2019} introduced the Pell graphs as a graph family associated with the Pell sequence. These graphs share several structural properties with Fibonacci cubes; in particular, Pell graphs are both daisy cubes and median graphs \cite{M2019,EKM2023}, and hence are partial cubes. Motivated by the \(k\)-Fibonacci sequence, Ir\v{s}i\v{c}, Klav\v{z}ar, and Tan \cite{IKT2023} subsequently introduced the generalized Pell graphs \(\Pi_{n,k}\), whose orders are \(F_{n+1,k}\). They established a fundamental recursive decomposition and determined several enumerative, metric, and structural properties of this family. In particular, every generalized Pell graph is a median graph. However, unlike Fibonacci cubes and Pell graphs, generalized Pell graphs are not daisy cubes for \(n\ge3\) and \(k\ge3\) \cite{M2026}, revealing a structural distinction between the generalized family and its classical predecessors.

Similar recursive structures also arise in several other graph families, although their adjacency relations and structural properties may differ. Do\v{s}li\'c and Podrug \cite{DP2024} introduced the metallic cubes $\Pi_n^a$ in 2024. These graphs have the same order and size as the corresponding generalized Pell graphs, but their adjacency structure is different. Metallic cubes are median graphs \cite{DP2024}, but in general they are not daisy cubes~\cite{M2026}. Several structural and enumerative properties of metallic cubes were determined in \cite{DP2024}. Podrug \cite{P2025} subsequently introduced the more general Horadam cubes $\Pi_n^{a,b}$ in 2025, whose orders satisfy the recurrence $s_n^{a,b}=a s_{n-1}^{a,b}+b s_{n-2}^{a,b}$. This family contains the metallic cubes as the case $b=1$. Podrug established their canonical decomposition, degree distribution, median structure, and several Hamiltonicity results. Another related family, the Munarini graphs $M_{n,k}$, was recently introduced by Mollard in 2026~\cite{M2026}. These graphs have the same vertex set, order, and size as generalized Pell graphs, but a different adjacency relation. Every Munarini graph is both a median graph and a daisy cube, and this family contains Fibonacci cubes and Pell graphs as special cases. Metallic and Horadam cubes have also been connected with resonance graphs of benzenoid and phenylene systems~\cite{DP2026}.

Hamiltonicity has been studied in Pell graphs and several related recursive graph families. Ir\v{s}i\v{c}, Klav\v{z}ar, and Tan \cite{IKT2023} proved that every generalized Pell graph is traceable, thereby extending the corresponding result for Pell graphs, but they left the characterization of its Hamiltonian members as an open problem (Problem~5.9). More recently, Do\v{s}li\'c and Podrug \cite{DP2024} investigated Hamiltonian paths and cycles in metallic cubes, while Podrug \cite{P2025} proved that every Horadam cube of even order with $n>2$ is Hamiltonian. Because generalized Pell graphs have a different adjacency rule, this result does not directly settle the problem for them. In this paper, we resolve Problem~5.9 of \cite{IKT2023} by giving a complete characterization of the Hamiltonian generalized Pell graphs.

\begin{theorem}\label{thm:intro-hamiltonicity}
Let $n\geq0$ and $k\geq2$. Then $\Pi_{n,k}$ is Hamiltonian if and only if $n\geq3$ and the order of $\Pi_{n,k}$ is even.
\end{theorem}

Vertex connectivity $\kappa(G)$ and edge connectivity $\lambda(G)$ are also fundamental parameters for these recursively defined graph families. Azarija et al. \cite{AKLR2015} determined both parameters for Fibonacci and Lucas cubes and investigated related generalizations. For generalized Pell graphs, Ir\v{s}i\v{c}, Klav\v{z}ar, and Tan \cite{IKT2023} posed the problem of determining their vertex and edge connectivity (Problem~5.11). Although metallic cubes, Horadam cubes, and Munarini graphs have been studied from various structural and enumerative perspectives, their exact connectivity parameters remained undetermined in those studies \cite{DP2024,P2025,M2026}.

A common feature of these graph families is that their recursive decompositions involve Cartesian products and smaller graphs attached through matching edges. This suggests an approach based on the matched sum of graphs, introduced by Georges and Mauro \cite{GM2002}, in which two graphs with disjoint vertex sets of the same order are joined by a perfect matching. Balbuena, Garc\'ia-V\'azquez, and Marcote \cite{BGVM2008} studied the connectivity of matched sum graphs, establishing lower bounds for their vertex and edge connectivity and investigating related conditional connectivity parameters. Chen et al.\ \cite{CCHL2022} also studied connectivity bounds for matching composition networks, which join two connected graphs of the same order by a perfect matching. However, the recursive decompositions considered here generally involve graphs of different orders, with matching edges saturating only the smaller graph.

Motivated by these decompositions, we introduce the asymmetric matched sum and establish general bounds on vertex connectivity in terms of the host and guest graphs. We then extend this approach to recursive constructions that combine Cartesian products with successive asymmetric matched sums. As applications, we solve Problem~5.11 of Ir\v{s}i\v{c}, Klav\v{z}ar, and Tan \cite{IKT2023} and determine the exact vertex and edge connectivities of four families of partial cubes.

\begin{theorem}\label{thm:intro-connectivity}
Let $n\geq1$. For $G_{n}\in \{\Pi_{n,k},M_{n,k},\Pi_n^a,\Pi_n^{a,b}\}$ with $k\geq2$, $a\geq2$, and $b\geq1$,
\[
\kappa(G_{n})=\lambda(G_{n})=\delta(G_{n})=\left\lceil\frac{n}{2}\right\rceil.
\]
\end{theorem}

The paper is organized as follows. Section~2 recalls the necessary notation and the basic properties of generalized Pell graphs. Section~3 presents the Hamiltonicity characterization for generalized Pell graphs. Section~4 develops the asymmetric matched sum method and applies it to generalized Pell graphs, Munarini graphs, metallic cubes, and Horadam cubes. The final Section~5 summarizes the main results and raises a question about extending the asymmetric matched sum approach to Lucas cubes and their analogues.

\section{Preliminaries}\label{sec:preliminaries}

For a graph \(G\), we denote its \emph{vertex set} and \emph{edge set} by \(V(G)\) and \(E(G)\), respectively. The \emph{order} and \emph{size} of \(G\) are \(|V(G)|\) and \(|E(G)|\). A graph is \emph{trivial} if it has exactly one vertex, and \emph{nontrivial} otherwise. We write \(G\cong H\) when \(G\) and \(H\) are \emph{isomorphic}. For vertices \(x,y\in V(G)\), we write \(x\sim y\) if \(x\) and \(y\) are \emph{adjacent}, and \([x,y]\) for the \emph{edge} joining them. The \emph{degree} of \(v\in V(G)\) is denoted by \(\deg_G(v)\). The \emph{minimum degree} of \(G\) is \(\delta(G)=\min_{v\in V(G)}\deg_G(v).\) For \(S\subseteq V(G)\), the subgraph \emph{induced} by \(S\) is denoted by \(G[S]\), while \(G-S=G[V(G)\setminus S].\) For an edge \(e\in E(G)\), the graph obtained from \(G\) by deleting \(e\) is denoted by \(G-e\). The \emph{complete graph}, the \emph{path}, and the \emph{cycle} on \(m\) vertices are denoted by \(K_m\), \(P_m\), and \(C_m\), respectively. We write \(\langle v_0,v_1,\ldots,v_\ell\rangle\) and \(\langle v_0,v_1,\ldots,v_\ell,v_0\rangle\) for the path and the cycle whose vertices occur in the indicated order.

A \emph{matching} in a graph \(G\) is a set of edges no two of which share an endpoint. A matching \(M\) is said to \emph{saturate} a set \(S\subseteq V(G)\) if every vertex of \(S\) is incident with an edge of \(M\). In particular, \(M\) is a \emph{perfect matching} if it saturates \(V(G)\). Given two graphs \(G\) and \(H\) such that \(V(G)\cap V(H)=\emptyset\), we define their \emph{disjoint union} \(G\mathbin{\dot\cup}H\) as the graph with vertex set \(V(G)\cup V(H)\) and edge set \(E(G)\cup E(H)\). For a family of graphs \(\{G_i\}_{i\in I}\) with pairwise disjoint vertex sets, we define their disjoint union \(\mathop{\dot\bigcup}_{i\in I}G_i\) analogously.

The \emph{Cartesian product} \(G\square H\) has vertex set \(V(G)\times V(H)\), where \((g,h)\) and \((g',h')\) are adjacent if either \(g=g'\) and \([h,h']\in E(H)\), or \(h=h'\) and \([g,g']\in E(G)\). For a fixed \(g\in V(G)\), the subgraph induced by \(\{g\}\times V(H)\) is called the \emph{\(H\)-layer} corresponding to \(g\) and is denoted by \({}^{g}H\). Similarly, for a fixed \(h\in V(H)\), the subgraph induced by \(V(G)\times\{h\}\) is a \emph{\(G\)-layer} corresponding to \(h\) and is denoted by \(G^{h}\). If \(g\neq g'\), then the vertices \((g,h)\in {}^{g}H\) and \((g',h)\in {}^{g'}H\) are called \emph{corresponding vertices} in the two \(H\)-layers.

Let \(G\) and \(H\) be graphs with disjoint vertex sets. Assume that \(|V(G)|=|V(H)|\), and let \(\varphi:V(H)\to V(G)\) be a bijection. The \emph{matched sum} of \(G\) and \(H\) with respect to \(\varphi\), denoted by \(G\oplus_{\varphi}H\), is the graph with vertex set \(V(G\oplus_{\varphi}H)=V(G)\mathbin{\dot\cup}V(H)\) and edge set
\[
E(G\oplus_{\varphi}H)=E(G)\cup E(H)\cup\{[v,\varphi(v)]:v\in V(H)\}
\]
\cite{GM2002,BGVM2008}. Thus, the added edges form a perfect matching between \(V(G)\) and \(V(H)\). The recursive decompositions considered in this paper also require an asymmetric version of the above construction.

\begin{definition}
Let \(G\) and \(H\) be graphs with disjoint vertex sets, and let \(\varphi:V(H)\to V(G)\) be an injection. We call \(G\) the \emph{host graph} and \(H\) the \emph{guest graph}. The \emph{asymmetric matched sum} of \(G\) and \(H\) with respect to \(\varphi\), denoted by \(G\odot_{\varphi}H\), is the graph with
\[
V(G\odot_{\varphi}H)=V(G)\mathbin{\dot\cup}V(H)
\]
and
\[
E(G\odot_{\varphi}H)=E(G)\cup E(H)\cup\{[v,\varphi(v)]:v\in V(H)\}.
\]
\end{definition}

The added edges form a matching saturating \(V(H)\). If \(\varphi\) is bijective, this construction coincides with the usual matched sum. Otherwise, the matching need not saturate \(V(G)\).

For a connected nontrivial graph \(G\), the vertex connectivity \(\kappa(G)\) is the minimum number of vertices whose deletion disconnects \(G\) or leaves a single vertex, while the edge connectivity \(\lambda(G)\) is the minimum number of edges whose deletion disconnects \(G\). For complete graphs, we use the standard convention \(\kappa(K_m)=m-1\), including \(\kappa(K_1)=0\). We set \(\kappa(G)=\lambda(G)=0\) when \(G\) is disconnected, and \(\lambda(K_1)=0\). We shall use Whitney's inequalities \cite{W1932}
\begin{equation}\label{eq:whitney}
  \kappa(G)\leq \lambda(G)\leq \delta(G)
\end{equation}
for every graph \(G\).

A \emph{Hamiltonian path} of \(G\) is a path containing every vertex of \(G\), and \(G\) is called \emph{traceable} if it has a Hamiltonian path. A \emph{Hamiltonian cycle} is a cycle containing every vertex of \(G\), and \(G\) is called \emph{Hamiltonian} if it has a Hamiltonian cycle.

We next introduce some notation for words. The \emph{empty word} is denoted by \(\varepsilon\). If \(x\) is a symbol and \(r\geq0\), then \(x^r\) denotes the word consisting of \(r\) consecutive copies of \(x\). For strings \(\alpha=x_1\cdots x_n\) and \(\beta=y_1\cdots y_m\), we define their \emph{concatenation} as \(\alpha\beta=x_1\cdots x_n y_1\cdots y_m\). If \(w\) is a word and \(\mathcal A\) is a set of words, then \(w\mathcal A=\{wu:u\in\mathcal A\}.\) If \(X\) is a graph whose vertices are words, then \(wX\) denotes the copy of \(X\) obtained by prefixing \(w\) to every vertex of \(X\). If \(w\) is a word over an alphabet \(\Sigma\) and \(a\in\Sigma\), then a \emph{run} of \(a\)'s is a maximal subword of \(w\) such that all of its letters are \(a\) (sometimes called a \emph{block}).

A \emph{generalized Pell string} of length \(n\) is a word over the alphabet \(\{0,1,\ldots,k\}\) in which every run of the letter \(k\) has even length. Equivalently, such a string may be regarded as a word over the alphabet \(\{0,1,\ldots,k-1,kk\}\). Let \(\mathcal F_{n,k}\) denote the set of all generalized Pell strings of length \(n\) for \(n\ge0\) and \(k\ge2\). Then \(\mathcal F_{0,k}=\{\varepsilon\}\), \(\mathcal F_{1,k}=\{0,1,\ldots,k-1\}\), and for \(n\ge2\),
\begin{equation}\label{eq:decomp}
 \mathcal F_{n,k}
 =\dot\cup_{i=0}^{k-1}i\mathcal F_{n-1,k}
 \;\dot\cup\;kk\mathcal F_{n-2,k}.
\end{equation}
Therefore, \(|\mathcal F_{n,k}|=F_{n+1,k}\), where the numbers \(F_{m,k}\) satisfy \(F_{0,k}=0\), \(F_{1,k}=1\), and
\[
 F_{m,k}=kF_{m-1,k}+F_{m-2,k}
\]
for \(m\ge2\). Note that when \(k=2\), generalized Pell strings coincide with ordinary Pell strings.

The generalized Pell graph \(\Pi_{n,k}\) has vertex set \(\mathcal F_{n,k}\). Two vertices are adjacent if one string can be transformed into the other by either changing a single symbol \(i\) to \(i+1\) or vice versa, for some \(0\le i\le k-2\), or by replacing a block \((k-1)(k-1)\) with \(kk\) or vice versa, provided the resulting word remains a generalized Pell string. Clearly, \(\Pi_{n,2}\) is the usual Pell graph.

For \(n\ge2\), the \emph{fundamental decomposition} of \(\Pi_{n,k}\) is described as follows. For each \(j\in\{0,\ldots,k-1\}\), the subgraph induced by \(j\mathcal F_{n-1,k}\) is isomorphic to \(\Pi_{n-1,k}\), and we denote this copy by \(j\Pi_{n-1,k}\). Similarly, the subgraph induced by \(kk\mathcal F_{n-2,k}\) is isomorphic to \(\Pi_{n-2,k}\), and is denoted by \(kk\Pi_{n-2,k}\). The \(k\) prefix copies
\(
0\Pi_{n-1,k},\,1\Pi_{n-1,k},\,\ldots,\,(k-1)\Pi_{n-1,k}
\)
induce a subgraph isomorphic to \(P_k\square\Pi_{n-1,k}\). More precisely, for every \(j\in\{1,\ldots,k-1\}\) and \(w\in\mathcal F_{n-1,k}\), the vertices \((j-1)w\) and \(jw\) are adjacent.

\begin{figure}[htbp]
	\centering
	\includegraphics[width=0.95\linewidth]{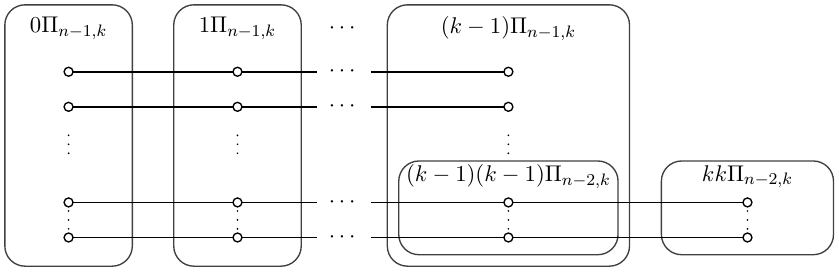}
	\caption{The fundamental decomposition of $\Pi_{n,k}$.}
	\label{decom}
\end{figure}

To express this structure in terms of asymmetric matched sums, set \(X_0=0\Pi_{n-1,k}\), and define
\(
X_1=X_0\odot_{\varphi_1}1\Pi_{n-1,k},
\)
where \(\varphi_1(1w)=0w\) for \(w\in\mathcal F_{n-1,k}\). For \(2\leq j\leq k-1\), define recursively
\(
X_j=X_{j-1}\odot_{\varphi_j}j\Pi_{n-1,k},
\)
where \(\varphi_j(jw)=(j-1)w\) for \(w\in\mathcal F_{n-1,k}\). Thus, \(X_{k-1}\cong P_k\square\Pi_{n-1,k}\). For every \(w\in\mathcal F_{n-2,k}\), the vertex \(kkw\) has exactly one neighbor in \(X_{k-1}\), namely \((k-1)(k-1)w\). Hence, for \(n\geq2\),
\[
\Pi_{n,k}
=
X_{k-1}\odot_{\varphi_k}kk\Pi_{n-2,k},
\]
where \(\varphi_k(kkw)=(k-1)(k-1)w\) for \(w\in\mathcal F_{n-2,k}\). See Fig.~\ref{decom}.

\section{Hamiltonian cycles in generalized Pell graphs}\label{sec:hamiltonicity}

Throughout this section, we assume \(k\geq2\). We first establish the parity condition that a Hamiltonian generalized Pell graph must satisfy. We then develop the path constructions needed to obtain Hamiltonian cycles, with separate constructions for even and odd values of \(k\).

The following lemma gives a Hamiltonian cycle construction for the Cartesian product of an even path and a graph with a Hamiltonian path.

\begin{lemma}\label{lem:prism}
Let \(H\) have a Hamiltonian path \(P=\langle v_0,v_1,\cdots, v_{m-1}\rangle\), \(m\ge 2\), and let \(r\ge 2\) be even. Fix an index \(s\in\{0,\ldots,m-2\}\), and hence an edge \([v_s,v_{s+1}]\) of \(P\). Let \(P_{r}=\langle0,1,\ldots, r-1\rangle\). Then \(P_r\BoxProd H\) has a Hamiltonian cycle \(C\) with the following properties:
\begin{enumerate}[label=(\alph*)]
\item in \(^{0} H\) and \(^{r-1} H\), every edge of the copy of \(P\) belongs to \(C\);
\item in each \(^{i} H\) with \(1\le i\le r-2\), every edge of the copy of \(P\) other than the copy of \([v_s,v_{s+1}]\) belongs to \(C\).
\end{enumerate}
\end{lemma}

\begin{proof}
For \(0\le i\le r-1\) and \(0\le j\le m-1\), let \(^{i}v_j\) denote the copy of \(v_j\) in the \(H\)-layer \(^{i}H\). Thus, \(^{i}P=\langle{}^{i}v_0,{}^{i}v_1,\cdots,{}^{i}v_{m-1}\rangle\) is the copy of \(P\) in \(^{i}H\). Since \(P_r=\langle 0,1,\ldots,r-1\rangle\), for every \(0\le i\le r-2\) and every \(0\le j\le m-1\), the vertices \(^{i}v_j\) and \(^{i+1}v_j\) are adjacent in \(P_r\BoxProd H\).

Since \(r\) is even, we may pair the \(H\)-layers as \((^{0}H,{}^{1}H),\, (^{2}H,{}^{3}H),\, \ldots,\, (^{r-2}H,{}^{r-1}H).\) For each \(q\in\left\{0,1,\ldots,\frac{r}{2}-1\right\},\) the two copies \(^{2q}P\) and \(^{2q+1}P\), together with the two matching edges \([{}^{2q}v_0,{}^{2q+1}v_0]\) and \([{}^{2q}v_{m-1},{}^{2q+1}v_{m-1}],\) form the cycle \(C^{(q)}=\langle{}^{2q}v_0,{}^{2q}v_1,\ldots,{}^{2q}v_{m-1}, {}^{2q+1}v_{m-1},\\{}^{2q+1}v_{m-2},\ldots,{}^{2q+1}v_0,{}^{2q}v_0\rangle.\) Because \(P\) is a Hamiltonian path of \(H\), the cycle \(C^{(q)}\) contains every vertex of the two layers \(^{2q}H\) and \(^{2q+1}H\). Hence \(C^{(0)},C^{(1)},\ldots,C^{(\frac r2-1)}\) are mutually vertex-disjoint cycles whose union contains every vertex of \(P_r\BoxProd H\).

The cycle \(C^{(q)}\) contains the edge \([{}^{2q+1}v_s,{}^{2q+1}v_{s+1}],\) while \(C^{(q+1)}\) contains the edge \([{}^{2q+2}v_s,\\{}^{2q+2}v_{s+1}].\) Delete these two edges and add the matching edges \([{}^{2q+1}v_s,{}^{2q+2}v_s]\) and \([{}^{2q+1}v_{s+1},\\{}^{2q+2}v_{s+1}].\) This switch combines the two cycles into one cycle that contains all vertices of both. Performing this operation successively for \(q=0,1,\ldots,\frac r2-2\) merges all the cycles \(C^{(0)},C^{(1)},\ldots,C^{(\frac r2-1)}\) into one cycle \(C\). Since their union contains every vertex of \(P_r\BoxProd H\), the resulting cycle \(C\) is Hamiltonian.

During the above switches, edges are deleted only from the layers \(^{1}H,{}^{2}H,\ldots,{}^{r-2}H.\) Therefore, every edge of the copy of \(P\) in \(^{0}H\) and \(^{r-1}H\) belongs to \(C\). Moreover, every internal index \(i\in\{1,\ldots,r-2\}\) occurs exactly once in one of the pairs \((2q+1,2q+2),\) \(0\le q\le \frac r2-2.\) Thus, in the layer \(^{i}H\), the only edge of the copy \(^{i}P\) that is deleted is \([{}^{i}v_s,{}^{i}v_{s+1}],\) the copy of \([v_s,v_{s+1}]\). All other edges of \(^{i}P\) remain in \(C\).
\end{proof}


\begin{observation}\label{obs:paths}
Suppose that $R$ is a path or cycle containing a subpath $\langle x_0^{+},x_1^{+},\cdots, x_{m-1}^{+}\rangle$, where $m\ge 2$ is even. Let $\langle x_0^{-},x_1^{-},\cdots, x_{m-1}^{-}\rangle$ be a path whose vertex set is disjoint from $V(R)$, and assume that $x_i^{+}\sim x_i^{-}$ for every $0\le i\le m-1$. Then this subpath of $R$ can be replaced by
$$\langle x_0^{+},x_0^{-},x_1^{-},x_1^{+},x_2^{+},x_2^{-},x_3^{-},x_3^{+}, \ldots, x_{m-2}^{+},x_{m-2}^{-},x_{m-1}^{-},x_{m-1}^{+}\rangle,$$
which is a path containing all $2m$ vertices of the two paths.
\end{observation}

Since the graphs $\Pi_{n,k}$ are median graphs \cite{IKT2023}, they are bipartite. We require an exact description of the difference between the orders of their two bipartition classes.

For $t\in\cF_{n,k}$, let $|t|_i$ denote the number of occurrences of the letter $i$. Because every run of $k$ has even length, $\frac{|t|_k}{2}$ is an integer. Define the weight of $t$ by
$$
\omega(t)
=
\sum_{i=0}^{k-1} i|t|_i
+
(2k-1)\frac{|t|_k}{2}.
$$
Changing $i$ to $i+1$ changes $\omega$ by 1, while replacing $(k-1)(k-1)$ by $kk$ changes it by $(2k-1)-2(k-1)=1$. Thus every edge changes the parity of $\omega$, and the sets
$V_0=\{t:\omega(t)\equiv 0\pmod 2\}$ and $V_1=\{t:\omega(t)\equiv 1\pmod 2\}$ form the bipartition of $\Pi_{n,k}$.

Let
$$
D_{n,k}=|V_0|-|V_1|
=
\sum_{t\in\cF_{n,k}}(-1)^{\omega(t)}.
$$

\begin{proposition}\label{prop:imbalance}
For $n\ge 2$,
\begin{equation}\label{eq:Drec}
D_{n,k}
=
\left(\sum_{i=0}^{k-1}(-1)^i\right)D_{n-1,k}
-D_{n-2,k},
\end{equation}
with $D_{0,k}=1$ and $D_{1,k}=\sum_{i=0}^{k-1}(-1)^i$. Therefore,
\begin{enumerate}[label=(\roman*)]
\item if $k$ is even, then $D_{2q,k}=(-1)^q$, $D_{2q+1,k}=0$;

\item if $k$ is odd, then $(D_{n,k})_{n\ge 0}$ is periodic with period 6 and repeating pattern \(1,1,0,-1,-1,0\). In particular, $D_{n,k}=0$ if and only if $n\equiv 2\pmod 3.$
\end{enumerate}
\end{proposition}

\begin{proof}
Recall that $D_{n,k}=\sum_{t\in\mathcal F_{n,k}}(-1)^{\omega(t)}.$ By \eqref{eq:decomp}, $\mathcal F_{n,k}=\dot{\bigcup}_{i=0}^{k-1} i\mathcal F_{n-1,k}\;\dot{\cup}\;kk\mathcal F_{n-2,k}.$ We compute the contributions of these two types of strings separately.

Let $t\in\mathcal F_{n-1,k}$. Prefixing $t$ by $i\in\{0,\ldots,k-1\}$ increases $\omega(t)$ by $i$; hence $\omega(it)=\omega(t)+i$. It follows that the contribution of the set $i\mathcal F_{n-1,k}$ to $D_{n,k}$ is $\sum_{t\in\mathcal F_{n-1,k}}(-1)^{\omega(it)}=(-1)^iD_{n-1,k}.$ Now let $t\in\mathcal F_{n-2,k}$. Prefixing $t$ by $kk$ increases $\omega(t)$ by $2k-1$. Since $2k-1$ is odd, $(-1)^{\omega(kkt)}=(-1)^{2k-1}(-1)^{\omega(t)}=-(-1)^{\omega(t)}.$ Thus the contribution of $kk\mathcal F_{n-2,k}$ is $-D_{n-2,k}.$ Adding the contributions over all parts of the disjoint decomposition yields $$D_{n,k}=\left(\sum_{i=0}^{k-1}(-1)^i\right)D_{n-1,k}-D_{n-2,k},$$ which is precisely \eqref{eq:Drec}. Since $\mathcal F_{0,k}=\{\varepsilon\}$ and $\omega(\varepsilon)=0$, we have $D_{0,k}=(-1)^{\omega(\varepsilon)}=1.$ Moreover, $\mathcal F_{1,k}=\{0,1,\ldots,k-1\}$, and for $i\in\{0,\ldots,k-1\}$ we have $\omega(i)=i$. Hence $D_{1,k}=\sum_{i=0}^{k-1}(-1)^{\omega(i)}=\sum_{i=0}^{k-1}(-1)^i$.

Assume that $k$ is even. Then $\sum_{i=0}^{k-1}(-1)^i=0,$ and hence $D_{n,k}=-D_{n-2,k}.$ Moreover, $D_{0,k}=1$ and $D_{1,k}=\sum_{i=0}^{k-1}(-1)^i=0.$ Repeated application of the recurrence gives $D_{2q,k}=(-1)^q$ and $D_{2q+1,k}=0$ for every $q\ge 0$.

Assume that $k$ is odd. Then $\sum_{i=0}^{k-1}(-1)^i=1$, and hence $D_{n,k}=D_{n-1,k}-D_{n-2,k}$, with $D_{0,k}=D_{1,k}=1$. The recurrence yields $D_{2,k}=0$, $D_{3,k}=-1$, $D_{4,k}=-1$, $D_{5,k}=0$, $D_{6,k}=1$, and $D_{7,k}=1$. Since $D_{6,k}=D_{0,k}$ and $D_{7,k}=D_{1,k}$, the order-two recurrence is periodic with period $6$ and repeating pattern $1,1,0,-1,-1,0$. In particular, $D_{n,k}=0$ if and only if $n\equiv2\pmod3$.
\end{proof}

In a Hamiltonian bipartite graph, the two bipartition classes have equal size; hence $D_{n,k}=0$. Proposition~\ref{prop:imbalance} characterizes the cases where $D_{n,k}=0$. The graphs $\Pi_{0,k}\cong K_{1}$ and $\Pi_{1,k}\cong P_k$ contain no cycle. In $\Pi_{2,k}$, the vertex $kk$ has the unique neighbor $(k-1)(k-1)$, so $\Pi_{2,k}$ cannot be Hamiltonian. Combining this observation with Proposition~\ref{prop:imbalance} gives the following necessary condition.

\begin{corollary}\label{cor:necessary}
If $\Pi_{n,k}$ with $k\ge2$ is Hamiltonian, then one of the following two conditions holds:
\begin{enumerate}
\item[(i)] $k$ is even and $n$ is odd;
\item[(ii)] $k$ is odd and $n\equiv2\pmod3$.
\end{enumerate}
Moreover, for $k\ge2$, none of $\Pi_{0,k}$, $\Pi_{1,k}$, and $\Pi_{2,k}$ is Hamiltonian.
\end{corollary}

Since $|V(\Pi_{n,k})|=F_{n+1,k}$, the parity of the order of $\Pi_{n,k}$ is determined directly by the recurrence $F_{m,k}=kF_{m-1,k}+F_{m-2,k}$ for $k\ge2$ with the initial values $F_{0,k}=0$ and $F_{1,k}=1$. If $k$ is even, then $F_{m,k}\equiv F_{m-2,k}\pmod 2$, so $F_{m,k}$ is even if and only if $m$ is even. If $k$ is odd, then $F_{m,k}\equiv F_{m-1,k}+F_{m-2,k}\pmod 2$; thus the parity pattern is periodic with period $3$ and repeating pattern $0,1,1$, and $F_{m,k}$ is even exactly when $m\equiv0\pmod3$. We therefore obtain the following result.

\begin{corollary}\label{cor:parity}
For $k\ge2$, the generalized Pell graph $\Pi_{n,k}$ has even order if and only if one of the following conditions holds:
\begin{enumerate}[label=(\roman*)]
\item $k$ is even and $n$ is odd;
\item $k$ is odd and $n\equiv2\pmod3$.
\end{enumerate}
\end{corollary}

Ir\v{s}i\v{c}, Klav\v{z}ar, and Tan \cite{IKT2023} proved the following result.

\begin{proposition}[\cite{IKT2023}]\label{pr:hampath}
For every $n\ge0$ and $k\ge2$, the graph $\Pi_{n,k}$ has a Hamiltonian path.
\end{proposition}

For the construction of Hamiltonian cycles, we require Hamiltonian paths with prescribed endpoints and prescribed subpaths. The following lemmas provide such families of paths.

\begin{lemma}\label{lem:extension}
Let $r\ge1$ and $k\ge2$. Assume that $P^{(r-1)}$ is a Hamiltonian path of $\Pi_{r-1,k}$ with an endpoint $u$, and that $P^{(r)}$ is a Hamiltonian path of $\Pi_{r,k}$ with an endpoint $(k-1)u$. Then $\Pi_{r+1,k}$ has a Hamiltonian path $P^{(r+1)}$ with the following properties:
\begin{enumerate}[label=(\roman*)]
\item $P^{(r+1)}$ contains $(k-1)P^{(r)}$ as a contiguous subpath;
\item $P^{(r+1)}$ contains the edge $f_{r+1}=[kku,(k-1)(k-1)u]$;
\item $f_{r+1}$ does not belong to the subpath $(k-1)P^{(r)}$;
\item if $k$ is even, then $P^{(r+1)}$ has an endpoint $0(k-1)u$.
\end{enumerate}
\end{lemma}

\begin{proof}
If $r\ge2$, let $z$ denote the other endpoint of $P^{(r-1)}$; for $r=1$, set $z=u=\eps$. Let $w$ denote the other endpoint of $P^{(r)}$. Orient $P^{(r-1)}$ from $z$ to $u$, and orient $P^{(r)}$ from $(k-1)u$ to $w$. By the fundamental decomposition of $\Pi_{r+1,k}$, the $k$ prefix copies $0\Pi_{r,k},1\Pi_{r,k},\ldots,(k-1)\Pi_{r,k}$ induce a subgraph of $\Pi_{r+1,k}$ isomorphic to $P_{k}\BoxProd\Pi_{r,k}$, and consecutive copies are joined at corresponding vertices. In addition, the $kk$ prefix copy $kk\Pi_{r-1,k}$ induces a subgraph of $\Pi_{r+1,k}$ isomorphic to $\Pi_{r-1,k}$, and every vertex $kkx$ of $kk\Pi_{r-1,k}$ is adjacent to the corresponding vertex $(k-1)(k-1)x$ in the copy $(k-1)\Pi_{r,k}$.

Begin by traversing $kkP^{(r-1)}$ from $kkz$ to $kku$. Since $(k-1)u$ is an endpoint of $P^{(r)}$, the corresponding endpoint of $(k-1)P^{(r)}$ is $(k-1)(k-1)u$. Hence the edge $[kku,(k-1)(k-1)u]$ joins $kkP^{(r-1)}$ to $(k-1)P^{(r)}$. After traversing this edge, traverse $(k-1)P^{(r)}$ from $(k-1)(k-1)u$ to $(k-1)w$. Then continue through $(k-2)P^{(r)},(k-3)P^{(r)},\ldots, 0P^{(r)}$ successively in alternating directions, joining consecutive copies at their corresponding endpoints.

The resulting path visits every vertex of $kk\Pi_{r-1,k}$ and every vertex of the $k$ prefix copies $i\Pi_{r,k}$, $0\le i\le k-1$, exactly once. Hence it is a Hamiltonian path of $\Pi_{r+1,k}$; denote it by $P^{(r+1)}$.

By construction, the entire copy $(k-1)P^{(r)}$ is traversed continuously, so it is a contiguous subpath of $P^{(r+1)}$. Furthermore, the edge $f_{r+1}$ is exactly the edge used to join $kkP^{(r-1)}$ to $(k-1)P^{(r)}$, and therefore $f_{r+1}\in E(P^{(r+1)})$. Since the endpoint $kku$ of $f_{r+1}$ lies in $kk\Pi_{r-1,k}$, whereas $(k-1)P^{(r)}$ lies entirely in $(k-1)\Pi_{r,k}$, the edge $f_{r+1}$ is not contained in $(k-1)P^{(r)}$. Thus \textup{(i)}--\textup{(iii)} hold.

If $k$ is even, then the last copy $0P^{(r)}$ is traversed from $0w$ to $0(k-1)u$. Hence $0(k-1)u$ is an endpoint of $P^{(r+1)}$, which proves \textup{(iv)}.
\end{proof}

\begin{lemma}\label{lem:absorbing}
Let $r\ge1$ and $k\ge2$. Assume that $P^{(r)}$ is a Hamiltonian path of $\Pi_{r,k}$, that $P^{(r+1)}$ is a Hamiltonian path of $\Pi_{r+1,k}$ containing $(k-1)P^{(r)}$ as a contiguous subpath, and that $|V(\Pi_{r,k})|$ is even. For either endpoint $y$ of $P^{(r+1)}$, there exists a Hamiltonian path $P^{(r+2)}$ of $\Pi_{r+2,k}$ such that $0P^{(r+1)}$, oriented from $0y$, is an initial subpath. If $k$ is even, then the other endpoint of $P^{(r+2)}$ is $(k-1)y$.
\end{lemma}

\begin{proof}
Fix an endpoint $y$ of $P^{(r+1)}$ and orient $P^{(r+1)}$ from $y$ to its other endpoint. By the fundamental decomposition of $\Pi_{r+2,k}$, the prefix copies $0\Pi_{r+1,k},1\Pi_{r+1,k},\ldots,(k-1)\Pi_{r+1,k}$ induce a subgraph of $\Pi_{r+2,k}$ isomorphic to $P_{k}\BoxProd\Pi_{r+1,k}$, and consecutive copies are joined at corresponding vertices. Traverse $0P^{(r+1)},1P^{(r+1)},\ldots, (k-1)P^{(r+1)}$ successively in alternating directions, starting at $0y$. By hypothesis, $P^{(r+1)}$ contains $(k-1)P^{(r)}$ as a contiguous subpath; hence the final copy $(k-1)P^{(r+1)}$ contains $(k-1)(k-1)P^{(r)}$ as a contiguous subpath.

The prefix copy $kk\Pi_{r,k}$ induces a subgraph of $\Pi_{r+2,k}$ isomorphic to $\Pi_{r,k}$. The path $kkP^{(r)}$ is a Hamiltonian path of $kk\Pi_{r,k}$. Moreover, $(k-1)(k-1)P^{(r)}$ and $kkP^{(r)}$ are disjoint and parallel, because $(k-1)(k-1)x\sim kkx$ for every $x\in V(\Pi_{r,k})$. By assumption, $|V(\Pi_{r,k})|$ is even. Thus Observation~\ref{obs:paths} applies to the subpath $(k-1)(k-1)P^{(r)}$. Replacing this subpath by the alternating path formed from the two subpaths $(k-1)(k-1)P^{(r)}$ and $kkP^{(r)}$ preserves its two endpoints and inserts all vertices of $kkP^{(r)}$.

The resulting path contains every vertex of the $k$ prefix copies $i\Pi_{r+1,k}$, $0\le i\le k-1$, together with every vertex of $kk\Pi_{r,k}$, and hence it contains every vertex of $\Pi_{r+2,k}$ exactly once. Therefore it is a Hamiltonian path of $\Pi_{r+2,k}$; denote it by $P^{(r+2)}$.

The replacement changes only the final copy $(k-1)P^{(r+1)}$ and inserts vertices of $kk\Pi_{r,k}$. Since $k\ge2$, this final copy is distinct from the initial copy $0P^{(r+1)}$. Hence the initial copy $0P^{(r+1)}$ remains unchanged. Thus $P^{(r+2)}$ has $0P^{(r+1)}$, oriented from $0y$, as an initial subpath. If $k$ is even, the alternating traversal ends at $(k-1)y$. Since the replacement preserves its endpoints, $(k-1)y$ is the other endpoint of $P^{(r+2)}$.
\end{proof}

Suppose now that $k\geq3$ is odd. By Corollary~\ref{cor:parity}, $\Pi_{n,k}$ has even order exactly when $n\equiv2\pmod3$. We first construct Hamiltonian paths in $\Pi_{1,k}$ and $\Pi_{2,k}$ with suitable prescribed endpoints. The induction for larger $n$ proceeds in steps of three.

\begin{lemma}\label{lem:P1P2}
Let $k\ge3$ be odd. Then there exist Hamiltonian paths $P_{\mathrm{o}}^{(1)}$ of $\Pi_{1,k}$ and $P_{\mathrm{o}}^{(2)}$ of $\Pi_{2,k}$ such that $P_{\mathrm{o}}^{(1)}$ has a special endpoint $u_1=0$, while $P_{\mathrm{o}}^{(2)}$ has a special endpoint $(k-1)u_1=(k-1)0$.
\end{lemma}

\begin{proof}
Since $\Pi_{1,k}\cong P_{k}=\langle0,1,\ldots,k-1\rangle$, let $P_{\mathrm{o}}^{(1)}=\langle0,1,\ldots,k-1\rangle$ and choose $u_1=0$ as the special endpoint.

To construct $P_{\mathrm{o}}^{(2)}$, observe that the vertices $ij$ with $0\le i,j\le k-1$ induce a subgraph of $\Pi_{2,k}$ isomorphic to the grid $P_{k}\BoxProd P_{k}$. We first construct a Hamiltonian path of this grid from $(k-1)(k-1)$ to $(k-1)0$.

Traverse the columns indexed by $k-1,k-2,\ldots,2$ successively in alternating directions, starting at $(k-1)(k-1)$. More precisely, traverse column $k-1$ from $(k-1)(k-1)$ to $0(k-1)$, column $k-2$ from $0(k-2)$ to $(k-1)(k-2)$, and continue in this way, joining consecutive columns at their corresponding endpoints. Since $k$ is odd, the number $k-2$ of these columns is odd, so this part of the path ends at $02$.

\begin{figure}[htbp]
	\centering
\includegraphics[width=0.7\linewidth]{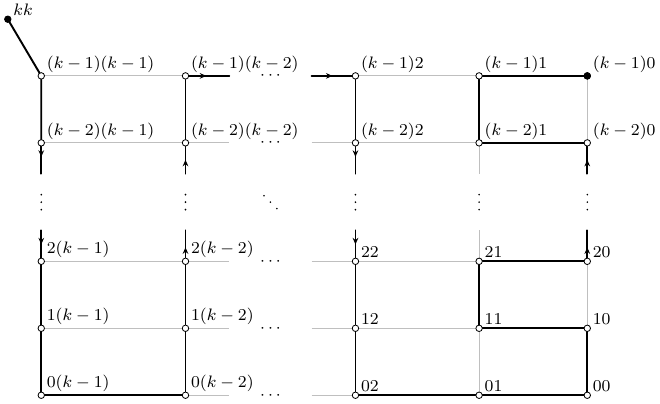}
	\caption{The Hamiltonian path $P_{o}^{(2)}$ of $\Pi_{2,k}$ from $kk$ to $(k-1)0=(k-1)u_1$.}
	\label{Pi12HP}
\end{figure}

From \(02\), continue with \(01,00,10,11,21,20,30,31,\ldots,(k-1)1,(k-1)0.\) After \(01,00\), the two vertices in row \(i\) are traversed as \(i0,i1\) for odd \(i\) and as \(i1,i0\) for even \(i\). Since \(k\) is odd, \(k-1\) is even, so the last two vertices are \((k-1)1\) and \((k-1)0\). Every two consecutive vertices in the above traversal are adjacent. Together with the previous traversal of the columns \(k-1,k-2,\ldots,2\), this gives a Hamiltonian path of \(P_{k}\BoxProd P_{k}\) from \((k-1)(k-1)\) to \((k-1)0\).

The only remaining vertex of \(\Pi_{2,k}\) is \(kk\), and \(kk\sim(k-1)(k-1)\). Prepending \(kk\) to the above grid path therefore yields a Hamiltonian path \(P_{\mathrm{o}}^{(2)}\) of \(\Pi_{2,k}\) from \(kk\) to \((k-1)0=(k-1)u_1\). Thus, \((k-1)u_1\) is a special endpoint of \(P_{\mathrm{o}}^{(2)}\), as required. The construction is illustrated in Fig.~\ref{Pi12HP}.
\end{proof}

For \(n\ge3\), we apply the fundamental decomposition of \(\Pi_{n,k}\) and then apply it once more to the copy \((k-1)\Pi_{n-1,k}\); this yields the following three parts of \(V(\Pi_{n,k})\):
$$
\begin{aligned}
\mathcal A_n
&=
\dot\bigcup_{i=0}^{k-2} i\mathcal F_{n-1,k},\\
\mathcal B_n
&=
\left(\dot\bigcup_{j=0}^{k-1}(k-1)j\mathcal F_{n-2,k}\right)
\dot\cup kk\mathcal F_{n-2,k},\\
\mathcal D_n
&=
(k-1)kk\mathcal F_{n-3,k}.
\end{aligned}
$$
Moreover, \(\Pi_{n,k}[\mathcal A_n]\cong P_{k-1}\BoxProd\Pi_{n-1,k}\), \(\Pi_{n,k}[\mathcal B_n]\cong P_{k+1}\BoxProd\Pi_{n-2,k}\), and \(\Pi_{n,k}[\mathcal D_n]\cong\Pi_{n-3,k}\).

For every \(r\ge5\) with \(r\equiv2\pmod3\), a Hamiltonian cycle is constructed as follows. Since the induction proceeds in steps of three, each stage records not only a Hamiltonian cycle but also a designated edge; deleting this edge yields a Hamiltonian path with an endpoint suitable for the ensuing recursive construction.

\begin{proposition}\label{prop:oinduction}
Let \(k\geq3\) be odd. For every \(r\geq5\) with \(r\equiv2\pmod3\), there exist a Hamiltonian path \(P_{\mathrm{o}}^{(r-1)}\) of \(\Pi_{r-1,k}\) with an endpoint \(u\) and a Hamiltonian cycle \(C^{(r)}\) of \(\Pi_{r,k}\) containing the edge \(p_r=[(k-2)u,(k-1)u]\), such that \(P_{\mathrm{o}}^{(r)}:=C^{(r)}-p_r\) is a Hamiltonian path of \(\Pi_{r,k}\) with endpoint \((k-1)u\).
\end{proposition}

\begin{figure}[t]
    \centering
    \begin{minipage}[b]{0.3\textwidth}
        \centering
        \includegraphics[width=\textwidth]{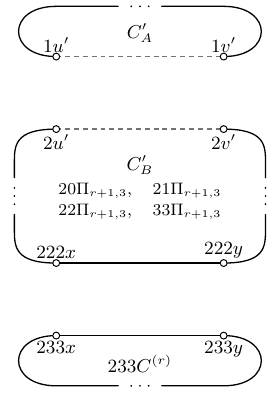}
        \caption*{(1)}
    \end{minipage}
    \hfill
    \begin{minipage}[b]{0.3\textwidth}
        \centering
        \includegraphics[width=\textwidth]{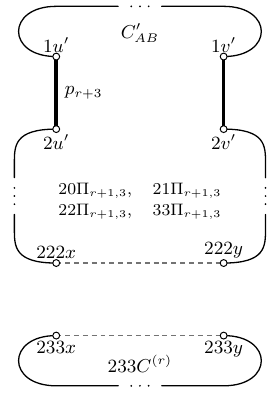}
        \caption*{(2)}
    \end{minipage}
    \hfill
    \begin{minipage}[b]{0.3\textwidth}
        \centering
        \includegraphics[width=\textwidth]{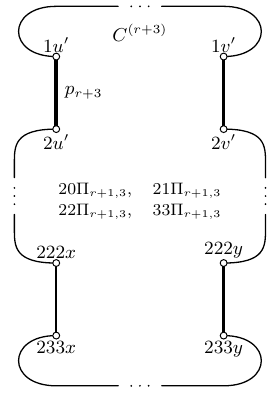}
        \caption*{(3)}
    \end{minipage}
    \caption{The construction of $C^{(r+3)}$ for $k=3$.}
    \label{C_ABC_r}
\end{figure}

\begin{proof}
We proceed by induction on \(r\).

For the base case \(r=5\), let \(P_{\mathrm{o}}^{(1)}\) and \(P_{\mathrm{o}}^{(2)}\) be the Hamiltonian paths given by Lemma~\ref{lem:P1P2}. Applying Lemma~\ref{lem:extension} with \(r=2\), we obtain a Hamiltonian path \(P_{\mathrm{o}}^{(3)}\) of \(\Pi_{3,k}\) containing \((k-1)P_{\mathrm{o}}^{(2)}\) as a contiguous subpath and containing an edge \(f_3\) such that \(f_3\notin E((k-1)P_{\mathrm{o}}^{(2)})\). Since \(k\) is odd, \(|V(\Pi_{2,k})|=k^2+1\) is even. Hence, Lemma~\ref{lem:absorbing} yields a Hamiltonian path \(P_{\mathrm{o}}^{(4)}\) of \(\Pi_{4,k}\) having \(0P_{\mathrm{o}}^{(3)}\), with a prescribed orientation, as an initial subpath. Let \(u\) be the initial vertex of \(P_{\mathrm{o}}^{(4)}\), and let \([u,v]\) be its first edge. Thus, \(u\) is an endpoint of \(P_{\mathrm{o}}^{(4)}\) and \([u,v]\in E(0P_{\mathrm{o}}^{(3)})\).

For \(\mathcal A_5\), \(\Pi_{5,k}[\mathcal A_5] \cong P_{k-1}\BoxProd\Pi_{4,k}.\) Since \(k-1\) is even, choose any edge of \(P_{\mathrm{o}}^{(4)}\) as the prescribed switching edge and apply Lemma~\ref{lem:prism}. We obtain a Hamiltonian cycle \(C_A\) of \(\Pi_{5,k}[\mathcal A_5]\) containing every edge of the copy \((k-2)P_{\mathrm{o}}^{(4)}\). In particular, \([(k-2)u,(k-2)v]\in E(C_A).\)

For \(\mathcal B_5\), \(\Pi_{5,k}[\mathcal B_5]\cong P_{k+1}\BoxProd\Pi_{3,k}.\) Apply Lemma~\ref{lem:prism} to \(P_{\mathrm{o}}^{(3)}\), choosing \(f_3\) as the prescribed switching edge. This gives a Hamiltonian cycle \(C_B\) of \(\Pi_{5,k}[\mathcal B_5]\) containing every edge of the first copy \((k-1)0P_{\mathrm{o}}^{(3)}\). Since \([u,v]\in E(0P_{\mathrm{o}}^{(3)})\), we have \([(k-1)u,(k-1)v]\in E(C_B).\) In the copy \((k-1)(k-1)P_{\mathrm{o}}^{(3)}\), the only path edge that may be omitted is the copy of \(f_3\). Since \(f_3\notin E((k-1)P_{\mathrm{o}}^{(2)})\), the entire subpath \((k-1)(k-1)(k-1)P_{\mathrm{o}}^{(2)}\) remains in \(C_B\).

The path \((k-1)kkP_{\mathrm{o}}^{(2)}\) lies in the subgraph \(\Pi_{5,k}[\mathcal D_5]=(k-1)kk\Pi_{2,k}\). It is parallel to \((k-1)(k-1)(k-1)P_{\mathrm{o}}^{(2)}\), because \((k-1)(k-1)(k-1)x\sim(k-1)kkx\) for every \(x\in V(\Pi_{2,k})\). Since \(|V(\Pi_{2,k})|\) is even, Observation~\ref{obs:paths} allows us to replace \((k-1)(k-1)(k-1)P_{\mathrm{o}}^{(2)}\) in \(C_B\) by a path containing all vertices of \((k-1)kkP_{\mathrm{o}}^{(2)}\). The resulting cycle, denoted by \(C_{BD}\), is a Hamiltonian cycle of the subgraph induced by \(\mathcal B_5\cup\mathcal D_5\). This replacement does not affect the first copy \((k-1)0P_{\mathrm{o}}^{(3)}\), and hence \([(k-1)u,(k-1)v]\in E(C_{BD}).\)

Delete the edges \([(k-2)u,(k-2)v]\) and \([(k-1)u,(k-1)v]\) from \(C_A\) and \(C_{BD}\), respectively, and add \([(k-2)u,(k-1)u]\) and \([(k-2)v,(k-1)v]\). The two added edges are matching edges between the prefix copies \((k-2)\Pi_{4,k}\) and \((k-1)\Pi_{4,k}\). This switch merges \(C_A\) and \(C_{BD}\) into a Hamiltonian cycle \(C^{(5)}\) of \(\Pi_{5,k}\).

Set \(p_5=[(k-2)u,(k-1)u].\) Then \(p_5\in E(C^{(5)})\), and \(P_{\mathrm{o}}^{(5)}:=C^{(5)}-p_5\) is a Hamiltonian path of \(\Pi_{5,k}\) with given endpoint \((k-1)u\). Since \(u\) is an endpoint of \(P_{\mathrm{o}}^{(4)}\), the assertion holds for \(r=5\).

Let \(r\ge5\) with \(r\equiv2\pmod3\), and assume that the assertion holds for \(r\). Thus, there exist a Hamiltonian path \(P_{\mathrm{o}}^{(r-1)}\) of \(\Pi_{r-1,k}\) with a special endpoint \(u\), and a Hamiltonian cycle \(C^{(r)}\) of \(\Pi_{r,k}\) containing \(p_r=[(k-2)u,(k-1)u]\), such that \(P_{\mathrm{o}}^{(r)}=C^{(r)}-p_r\) is a Hamiltonian path of \(\Pi_{r,k}\) with a special endpoint \((k-1)u\).

Apply Lemma~\ref{lem:extension} to \(P_{\mathrm{o}}^{(r-1)}\) and \(P_{\mathrm{o}}^{(r)}\). We obtain a Hamiltonian path \(P_{\mathrm{o}}^{(r+1)}\) of \(\Pi_{r+1,k}\) containing \((k-1)P_{\mathrm{o}}^{(r)}\) as a contiguous subpath and containing an edge \(f_{r+1}\) such that \(f_{r+1}\notin E((k-1)P_{\mathrm{o}}^{(r)})\). Choose an endpoint \(y\) of \(P_{\mathrm{o}}^{(r+1)}\). Since \(r\equiv2\pmod3\) and \(k\) is odd, Corollary~\ref{cor:parity} implies that \(|V(\Pi_{r,k})|\) is even. By Lemma~\ref{lem:absorbing}, there exists a Hamiltonian path \(P_{\mathrm{o}}^{(r+2)}\) of \(\Pi_{r+2,k}\) having \(0P_{\mathrm{o}}^{(r+1)}\), oriented from \(u'=0y\), as an initial subpath. Let \([u',v']\) be the first edge of \(P_{\mathrm{o}}^{(r+2)}\). Thus, \([u',v']\in E(0P_{\mathrm{o}}^{(r+1)})\).

For \(\mathcal A_{r+3}\), \(\Pi_{r+3,k}[\mathcal A_{r+3}] \cong P_{k-1}\BoxProd\Pi_{r+2,k}.\) Apply Lemma~\ref{lem:prism} to \(P_{\mathrm{o}}^{(r+2)}\), choosing any of its edges as the prescribed switching edge. The resulting Hamiltonian cycle \(C_A'\) contains every edge of the final copy \((k-2)P_{\mathrm{o}}^{(r+2)}\); the cycle \(C_A'\) for \(k=3\) is illustrated in Fig.~\ref{C_ABC_r} (1). In particular, \([(k-2)u',(k-2)v']\in E(C_A')\).

Similarly, \(\Pi_{r+3,k}[\mathcal B_{r+3}]\cong P_{k+1}\BoxProd\Pi_{r+1,k}.\) Apply Lemma~\ref{lem:prism} to \(P_{\mathrm{o}}^{(r+1)}\), choosing \(f_{r+1}\) as the prescribed switching edge. The resulting Hamiltonian cycle \(C_B'\) contains every edge of its first copy \((k-1)0P_{\mathrm{o}}^{(r+1)}\). Since \([u',v']\in E(0P_{\mathrm{o}}^{(r+1)})\), it follows that \([(k-1)u',(k-1)v']\in E(C_B').\) In the copy \((k-1)(k-1)P_{\mathrm{o}}^{(r+1)}\), the only path edge that may be omitted is the copy of \(f_{r+1}\). Since \(f_{r+1}\notin E((k-1)P_{\mathrm{o}}^{(r)})\), the entire subpath \((k-1)(k-1)(k-1)P_{\mathrm{o}}^{(r)}\) remains in \(C_B'\). The cycle \(C_B'\) for \(k=3\) is illustrated in Fig.~\ref{C_ABC_r} (1).

Delete the edges \([(k-2)u',(k-2)v']\) and \([(k-1)u',(k-1)v']\), and add \([(k-2)u',(k-1)u']\) and \([(k-2)v',(k-1)v']\). This switch combines \(C_A'\) and \(C_B'\) into a cycle \(C_{AB}'\) covering all vertices of \(\mathcal A_{r+3}\cup\mathcal B_{r+3}\). Set \(p_{r+3}=[(k-2)u',(k-1)u'].\) This switch for \(k=3\) is illustrated in Fig.~\ref{C_ABC_r} (2).

Let us incorporate \(\Pi_{r+3,k}[\mathcal D_{r+3}]\cong (k-1)kk\Pi_{r,k}\). Inside \(\mathcal D_{r+3}\), take the copy \((k-1)kkC^{(r)}\) of the Hamiltonian cycle \(C^{(r)}\). Choose any edge \([x,y]\) of \(P_{\mathrm{o}}^{(r)}=C^{(r)}-p_r\). Since \((k-1)(k-1)(k-1)P_{\mathrm{o}}^{(r)}\) remains in \(C_B'\), and the preceding switch between \(C_A'\) and \(C_B'\) takes place in \((k-1)0P_{o}^{(r+1)}\), this subpath also remains in \(C_{AB}'\). Hence, \([(k-1)(k-1)(k-1)x, (k-1)(k-1)(k-1)y]\in E(C_{AB}')\), whereas \([(k-1)kkx,(k-1)kky]\in E((k-1)kkC^{(r)}).\) Moreover, \((k-1)(k-1)(k-1)x\sim(k-1)kkx\) and \((k-1)(k-1)(k-1)y\sim(k-1)kky\). Delete the above two edges and add \([(k-1)(k-1)(k-1)x,(k-1)kkx]\) and \([(k-1)(k-1)(k-1)y,(k-1)kky]\). This switch combines \(C_{AB}'\) and \((k-1)kkC^{(r)}\) into a Hamiltonian cycle \(C^{(r+3)}\) of \(\Pi_{r+3,k}\).

The final switch takes place between the copies with prefixes \((k-1)(k-1)(k-1)\) and \((k-1)kk\), and therefore does not affect the edge \(p_{r+3}=[(k-2)u',(k-1)u']\). Therefore, \(P_{\mathrm{o}}^{(r+3)}:=C^{(r+3)}-p_{r+3}\) is a Hamiltonian path of \(\Pi_{r+3,k}\) with a special endpoint \((k-1)u'\). Since \(u'\) is an endpoint of \(P_{\mathrm{o}}^{(r+2)}\), the assertion of the proposition holds with \(r\) replaced by \(r+3\).

This completes the induction. The construction of \(C^{(r+3)}\) for \(k=3\) is illustrated in Fig.~\ref{C_ABC_r} (3).
\end{proof}

\begin{figure}[htbp]
	\centering
	\includegraphics[width=0.9\linewidth]{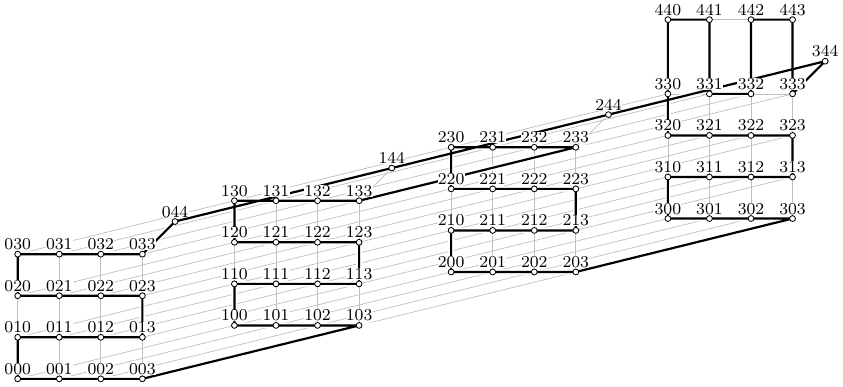}
	\caption{A Hamiltonian cycle of $\Pi_{3,4}$.}
	\label{kevenH}
\end{figure}

\begin{proof}[\textbf{Proof of Theorem~\ref{thm:intro-hamiltonicity}}]
The necessity follows from Corollaries~\ref{cor:necessary} and~\ref{cor:parity}, which rule out the existence of a Hamiltonian cycle when $n<3$ or when the order is odd.

Conversely, suppose that $n\geq3$ and $|V(\Pi_{n,k})|$ is even. By Corollary~\ref{cor:parity}, either $k$ is even and $n$ is odd, or $k$ is odd and $n\equiv2\pmod3$.

First, let $k$ be even, so that $n\geq3$ is odd. We first construct Hamiltonian paths $P_e^{(j)}$ of $\Pi_{j,k}$, $0\le j\le n-1$, each with a special endpoint $\rho_j$, such that
$\rho_j=(k-1)\rho_{j-1}$ if $j$ is odd, and, for every even $j\ge 2$, $\rho_j=0\rho_{j-1}$, and such that $P_e^{(j)}$ contains
$(k-1)P_e^{(j-1)}$ as a contiguous subpath.

We proceed by induction on $j$. Set $P_e^{(0)}=\langle\eps\rangle$, $\rho_0=\eps$, and $P_e^{(1)}=\langle0,1,\ldots,k-1\rangle$, $\rho_1=k-1$. Suppose that $j\ge 2$ and the required paths have already been constructed for all smaller indices. If $j$ is even, then $\rho_{j-1}=(k-1)\rho_{j-2}$. Applying Lemma~\ref{lem:extension} to $P_e^{(j-2)}$ and $P_e^{(j-1)}$ yields a Hamiltonian path $P_e^{(j)}$ containing $(k-1)P_e^{(j-1)}$ as a contiguous subpath and having an endpoint $\rho_j=0(k-1)\rho_{j-2}=0\rho_{j-1}$. If $j\ge 3$ is odd, then $P_e^{(j-1)}$ contains $(k-1)P_e^{(j-2)}$ as a contiguous subpath. Since $j-2$ is odd and $k$ is even, Corollary~\ref{cor:parity} implies that $|V(\Pi_{j-2,k})|$ is even. Applying Lemma~\ref{lem:absorbing} with $r=j-2$ and $y=\rho_{j-1}$ yields a Hamiltonian path $P_e^{(j)}$ with endpoints $0\rho_{j-1}$ and $(k-1)\rho_{j-1}$. Set $\rho_j=(k-1)\rho_{j-1}$. This completes the induction. In particular, $P_e^{(n-1)}$ is a Hamiltonian path of $\Pi_{n-1,k}$ containing $(k-1)P_e^{(n-2)}$ as a contiguous subpath.

By the fundamental decomposition of $\Pi_{n,k}$, the $k$ prefix copies $0\Pi_{n-1,k},1\Pi_{n-1,k}, \ldots,(k-1)\Pi_{n-1,k}$ induce a subgraph isomorphic to $P_k\BoxProd\Pi_{n-1,k}$. Since $k$ is even, applying Lemma~\ref{lem:prism} to $P_e^{(n-1)}$, with any of its edges as the prescribed switching edge, yields a Hamiltonian cycle $C$ of this product containing every edge of $(k-1)P_e^{(n-1)}$. Therefore, $C$ contains $(k-1)(k-1)P_e^{(n-2)}$ as a contiguous subpath. Since $n-2$ is odd, Corollary~\ref{cor:parity} gives that $|V(\Pi_{n-2,k})|$ is even. Moreover, the paths $(k-1)(k-1)P_e^{(n-2)}$ and $kkP_e^{(n-2)}$ are disjoint and parallel, since $(k-1)(k-1)x\sim kkx$ for every $x\in V(\Pi_{n-2,k})$. By Observation~\ref{obs:paths}, we may replace the subpath $(k-1)(k-1)P_e^{(n-2)}$ of $C$ with an alternating path through both parallel paths. This replacement preserves the endpoints of the original subpath and inserts every vertex of $kk\Pi_{n-2,k}$.

The resulting cycle contains all vertices of the $k$ prefix copies $i\Pi_{n-1,k}$, $0\le i\le k-1$, together with all vertices of $kk\Pi_{n-2,k}$. Hence, it is a Hamiltonian cycle of $\Pi_{n,k}$. This construction for $n=3$ and $k=4$ is illustrated in Fig.~\ref{kevenH}.

Now let $k$ be odd. Since $n\geq3$ and $n\equiv2\pmod3$, necessarily $n\geq5$. Proposition~\ref{prop:oinduction} supplies a Hamiltonian cycle $C^{(n)}$ of $\Pi_{n,k}$. Thus, $\Pi_{n,k}$ is Hamiltonian in both cases, completing the proof.
\end{proof}

\section{Vertex and edge connectivity}\label{sec:connectivity}

A classical lower bound on the vertex connectivity of Cartesian products, due to Sabidussi \cite{S1957}, will be used repeatedly.

\begin{lemma}[\cite{S1957}]\label{lem:product}
Let \(G\) and \(H\) be connected graphs. Then \(\kappa(G\BoxProd H)\geq\kappa(G)+\kappa(H)\).
\end{lemma}

The case in which one factor is \(K_1\) follows from \(G\square K_1\cong G\) and \(\kappa(K_1)=0\).

Equality in this bound does not hold in general; counterexamples were given by Fitina, Lenard, and Mills \cite{FLM2010}. In what follows, we use only the lower bound.

To bound the vertex connectivity of \(X\odot_{\varphi}H\), we use an auxiliary parameter that does not require either graph to be connected. For a nonempty set \(U\subseteq V(X)\), let \(N_X(U)=\{x\in V(X)\setminus U:x\text{ has a neighbor in }U\}\) be its external neighborhood. For \(A\subseteq V(X)\), put
\[
\Psi_X(A)=\min_{\varnothing\ne U\subseteq V(X)}\bigl(|N_X(U)|+|U\cap A|\bigr).
\]

\begin{theorem}\label{lem:attachment}
Let \(X\) and \(H\) be graphs with disjoint vertex sets, let \(\varphi:V(H)\to V(X)\) be an injection, and set \(G=X\odot_\varphi H\) and \(A=\varphi(V(H))\). Then
\begin{equation}\label{eq:attabounds}
\min\{\kappa(X)+\kappa(H),\Psi_X(A),\delta(H)+1\}
\leq\kappa(G)
\leq\min\{\Psi_X(A),\delta(H)+1\}.
\end{equation}
In particular, \(\kappa(G)\geq\min\{\kappa(X),\delta(H)+1\}\). If \(\kappa(X)\geq\delta(H)+1\), then \(\kappa(G)=\lambda(G)=\delta(G)=\delta(H)+1\).
\end{theorem}

\begin{proof}
Set \(\ell=\min\{\kappa(X)+\kappa(H),\Psi_X(A),\delta(H)+1\}.\) The lower bound is immediate if \(\ell=0\). Suppose that \(\ell\geq1\), and let \(S\subseteq V(G)\) with \(|S|<\ell\). Put \(S_X=S\cap V(X)\) and \(S_H=S\cap V(H)\). Since \(|V(X)|\geq|V(H)|\geq\delta(H)+1\geq\ell\), both \(X-S_X\) and \(H-S_H\) are nonempty.

If \(|S_X|<\kappa(X)\), then \(X-S_X\) is connected. If a component of \(H-S_H\), with vertex set \(T_{1}\), has no matching edge to \(X-S_X\), then \(\varphi(T_{1})\subseteq S_X\) and \(N_H(T_{1})\subseteq S_H\). The injectivity of \(\varphi\) gives \(|S|\geq|T_{1}|+|N_H(T_{1})|\geq\delta(H)+1\geq\ell\).
The second inequality follows by choosing any vertex of \(T_{1}\), all of whose neighbors in \(H\) lie in \(T_{1}\cup N_H(T_{1})\). This contradicts \(|S|<\ell\). Thus, every component of \(H-S_H\) has a matching edge to the connected graph \(X-S_X\), so \(G-S\) is connected.

Consider the case \(|S_X|\geq\kappa(X)\). Since \(|S|<\ell\leq\kappa(X)+\kappa(H)\), we have \(|S_H|<\kappa(H)\), and hence \(H-S_H\) is connected. If a component of \(X-S_X\), with vertex set \(T_{2}\), has no matching edge to \(H-S_H\), then \(N_X(T_{2})\subseteq S_X\) and \(\varphi^{-1}(T_{2}\cap A)\subseteq S_H\). Thus \(|S|\geq|N_X(T_{2})|+|T_{2}\cap A|\geq\Psi_X(A)\geq\ell\), again a contradiction. Every component of \(X-S_X\) therefore has a matching edge to \(H-S_H\), so \(G-S\) is connected. This proves the lower bound in \eqref{eq:attabounds}.

A vertex of minimum degree in \(H\) has degree \(\delta(H)+1\) in \(G\). Hence, \(\kappa(G)\leq\delta(G)\leq\delta(H)+1.\) This proves the upper bound in \eqref{eq:attabounds} for \(\Psi_X(A)\geq\delta(H)+1\). Otherwise, choose a nonempty set \(U\subseteq V(X)\) attaining \(\Psi_X(A)\), and set \(S=N_X(U)\cup\varphi^{-1}(U\cap A).\) Then \(|S|=\Psi_X(A)<\delta(H)+1\leq|V(H)|\). Thus, \(H-S\) is nonempty, while \(U\) remains in \(G-S\) and has no neighbor outside \(U\). It follows that \(G-S\) is disconnected and \(\kappa(G)\leq\Psi_X(A)\). This completes the proof of \eqref{eq:attabounds}.

We claim that \(\Psi_X(A)\geq\min\{\kappa(X),|V(H)|\}.\) Let \(\varnothing\ne U\subseteq V(X)\). If \(V(X)\setminus(U\cup N_X(U))\ne\varnothing\), then deleting \(N_X(U)\) separates \(U\) from this set, and hence \(|N_X(U)|\geq\kappa(X)\). Otherwise, \(U\cup N_X(U)=V(X)\), so \(|N_X(U)|+|U\cap A|\geq|A|=|V(H)|\). The claimed inequality follows by taking the minimum over \(U\). Since \(\delta(H)+1\leq|V(H)|\), the lower bound in \eqref{eq:attabounds} implies the simplified lower bound.

If \(\kappa(X)\geq\delta(H)+1\), then the simplified lower bound and Whitney's inequalities \eqref{eq:whitney} give \(\delta(H)+1\leq\kappa(G)\leq\lambda(G)\leq\delta(G)\leq\delta(H)+1\), which proves the last assertion.
\end{proof}

If \(|V(X)|=|V(H)|\), the injection \(\varphi\) is bijective, and hence \(A=V(X)\) and \(\Psi_X(A)=\delta(X)+1\). Since \(\delta(G)=\min\{\delta(X),\delta(H)\}+1\), the lower bound in \eqref{eq:attabounds} reduces to \(\kappa(G)\geq\min\{\kappa(X)+\kappa(H),\delta(G)\}.\) For connected \(X\) and \(H\), this recovers the matching composition bound of Chen et al. \cite[Theorem~3.2]{CCHL2022} and, under the corresponding minimum degree assumptions, the matched sum bound of Balbuena et al. \cite[Theorem~2.1]{BGVM2008}. More generally, Theorem~\ref{lem:attachment} allows the two graphs to have different orders and does not require them to be connected.

Theorem~\ref{lem:attachment} also applies repeatedly to recursive graph constructions. Let \(G_0\) be a connected graph. For each \(n\geq1\), choose a connected graph \(R_n\) and an integer \(q_n\geq0\), and form the host graph \(X_{n,0}=R_n\square G_{n-1}\). For each \(j\in\{1,\ldots,q_n\}\), take a nonempty graph \(H_{n,j}\) whose vertex set is disjoint from \(X_{n,j-1}\), together with an injection \(\varphi_{n,j}:V(H_{n,j})\to V(X_{n,j-1})\). Attach \(H_{n,j}\) to the current host along the matching induced by \(\varphi_{n,j}\). The resulting graphs satisfy
\begin{equation}\label{eq:recursiveconstruction}
X_{n,j}=X_{n,j-1}\odot_{\varphi_{n,j}}H_{n,j}
\end{equation}
for \(1\leq j\leq q_n\), and \(G_n\cong X_{n,q_n}\). We denote the set of vertices of the host used by the \(j\)th matching by \(A_{n,j}=\varphi_{n,j}(V(H_{n,j}))\). The graphs \(G_0\) and \(R_n\) are allowed to be trivial, and the guest graphs \(H_{n,j}\) need not be connected. When \(q_n=0\), no guest graph is attached and \(G_n\cong X_{n,0}\).

To track lower bounds on vertex connectivity along this construction, set \(b_0=\kappa(G_0)\) and, for \(n\geq1\), let \(b_{n,0}=\kappa(R_n)+b_{n-1}\). For \(1\leq j\leq q_n\), let
\[
b_{n,j}=\min\{b_{n,j-1}+\kappa(H_{n,j}),\Psi_{X_{n,j-1}}(A_{n,j}),\delta(H_{n,j})+1\}.
\]
We also write \(b_n=b_{n,q_n}\) and \(d_n=\min_{1\leq j\leq q_n}(\delta(H_{n,j})+1)\), where \(d_n=+\infty\) if \(q_n=0\).

\begin{theorem}\label{thm:recursive}
For the construction and notation above, let
\begin{equation}\label{eq:recurexplicit}
L_n=\min\left\{
\kappa(G_0)+\sum_{i=1}^{n}\kappa(R_i),\,
\min_{1\leq i\leq n}\left(d_i+\sum_{t=i+1}^{n}\kappa(R_t)\right)
\right\}.
\end{equation}
Empty sums are zero. Then, for every \(n\geq1\),
\begin{equation}\label{eq:recurbounds}
L_n\leq b_n\leq\kappa(G_n)\leq\lambda(G_n)\leq\delta(G_n).
\end{equation}
In particular, \(b_n=\delta(G_n)\) or \(L_n=\delta(G_n)\) implies \(\kappa(G_n)=\lambda(G_n)=\delta(G_n)\).
\end{theorem}

\begin{proof}
We observe that the graphs \(G_n\) and \(X_{n,j}\) are connected. By induction on \(n\), the Cartesian product \(X_{n,0}=R_n\square G_{n-1}\) is connected. Moreover, since every vertex of a guest graph has a matching edge to the host graph, the asymmetric matched sum \(X_{n,j}=X_{n,j-1}\odot_{\varphi_{n,j}}H_{n,j}\) is connected whenever \(X_{n,j-1}\) is, even if \(H_{n,j}\) is disconnected. Hence, \(G_n\cong X_{n,q_n}\) is connected for every \(n\ge 0\).

We prove \(\kappa(G_n)\geq b_n\) by induction on \(n\). The initial equality is \(b_0=\kappa(G_0)\). Suppose that \(\kappa(G_{n-1})\geq b_{n-1}\) for some \(n\geq1\). Since \(X_{n,0}=R_n\square G_{n-1}\), Lemma~\ref{lem:product} gives \(\kappa(X_{n,0})\geq\kappa(R_n)+\kappa(G_{n-1})\geq\kappa(R_n)+b_{n-1}=b_{n,0}\). Thus \(\kappa(X_{n,0})\geq b_{n,0}\). We now show by induction on \(j\in\{0,1,\ldots,q_n\}\) that \(\kappa(X_{n,j})\geq b_{n,j}\); the case \(j=0\) has just been established. Suppose \(1\leq j\leq q_n\) and \(b_{n,j-1}\leq\kappa(X_{n,j-1})\). Since \(X_{n,j}=X_{n,j-1}\odot_{\varphi_{n,j}}H_{n,j}\), inequality \eqref{eq:attabounds} gives
\[
\kappa(X_{n,j})\geq\min\{\kappa(X_{n,j-1})+\kappa(H_{n,j}),\Psi_{X_{n,j-1}}(A_{n,j}),\delta(H_{n,j})+1\}.
\]
Because \(\kappa(X_{n,j-1})\geq b_{n,j-1}\), replacing the first term in this minimum by the smaller quantity \(b_{n,j-1}+\kappa(H_{n,j})\) can only decrease the minimum. Hence \(\kappa(X_{n,j})\geq b_{n,j}\). This completes the induction on \(j\). Taking \(j=q_n\) yields \(b_n=b_{n,q_n}\leq\kappa(X_{n,q_n})=\kappa(G_n)\), which is the second inequality in \eqref{eq:recurbounds}.

As established in the proof of Theorem~\ref{lem:attachment}, \(\Psi_{X_{n,j-1}}(A_{n,j})\geq\min\{\kappa(X_{n,j-1}),|V(H_{n,j})|\}\). Since \(b_{n,j-1}\leq\kappa(X_{n,j-1})\) and \(\delta(H_{n,j})+1\leq|V(H_{n,j})|\), we have \(\Psi_{X_{n,j-1}}(A_{n,j})\geq\min\{b_{n,j-1},\delta(H_{n,j})+1\}\). The first and third terms in the definition of \(b_{n,j}\) are also at least this minimum. It follows that \(b_{n,j}\geq\min\{b_{n,j-1},\delta(H_{n,j})+1\}\). Applying this inequality successively for \(j=1,2,\ldots,q_n\) gives \(b_n=b_{n,q_n}\geq\min\{b_{n,0},d_n\}=\min\{\kappa(R_n)+b_{n-1},d_n\}\).
The same formula also holds for \(q_n=0\), since then \(d_n=+\infty\) and \(b_n=b_{n,0}=\kappa(R_n)+b_{n-1}\). On the other hand, setting \(L_0=\kappa(G_0)\), a direct computation from \eqref{eq:recurexplicit} shows that \(L_n=\min\{\kappa(R_n)+L_{n-1},\,d_n\}\) for every \(n\geq 1\). In fact, splitting off the terms with \(i=n\) in \eqref{eq:recurexplicit} produces exactly this recurrence. Since \(L_0=b_0\), induction on \(n\) now yields \(L_n\leq b_n\) for every \(n\geq 1\).

Combining the inequalities \(L_n\leq b_n\) and \(b_n\leq\kappa(G_n)\) with Whitney's inequalities \eqref{eq:whitney}, namely \(\kappa(G_n)\leq\lambda(G_n)\leq\delta(G_n)\), we obtain \eqref{eq:recurbounds}. Finally, if \(b_n=\delta(G_n)\), then \eqref{eq:recurbounds} reads \(\delta(G_n)=b_n\leq\kappa(G_n)\leq\lambda(G_n)\leq\delta(G_n)\), i.e.\ \(\kappa(G_n)=\lambda(G_n)=\delta(G_n)\). In particular, if \(L_n=\delta(G_n)\), then \(L_n\leq b_n\leq\delta(G_n)=L_n\) forces \(b_n=\delta(G_n)\), and the same conclusion follows.
\end{proof}

The four families considered here share a common recursive structure. Generalized Pell and Munarini graphs are defined on the same set of strings but use different adjacency rules, while Horadam cubes extend metallic cubes and reduce to them when \(b=1\). In each case, the graph of index \(n\) is built from a Cartesian product with a path or a star, together with one or more copies of the graph of index \(n-2\), attached to the product part by matching edges.

For generalized Pell graphs, the minimum degree is already known. Ir\v{s}i\v{c}, Klav\v{z}ar, and Tan \cite{IKT2023} established the formula for \(k\geq3\), and the case \(k=2\) is the corresponding result for Pell graphs \cite{M2019}.

\begin{proposition}[\cite{IKT2023, M2019}]\label{prop:gp}
For every \(n\geq1\) and \(k\geq2\), \(\delta(\Pi_{n,k})=\left\lceil\frac{n}{2}\right\rceil\).
\end{proposition}

The decomposition \eqref{eq:decomp} separates the vertices into the \(k\) prefix copies \(i\Pi_{n-1,k}\), where \(0\leq i\leq k-1\), and the copy \(kk\Pi_{n-2,k}\). The first \(k\) copies induce the host graph \(P_k\square\Pi_{n-1,k}\), while the last copy is the guest graph, isomorphic to \(\Pi_{n-2,k}\). The edges between these parts are precisely \([kkw,(k-1)(k-1)w]\) for \(w\in\mathcal F_{n-2,k}\). Thus, in \eqref{eq:recursiveconstruction}, we take \(G_0=K_1\), \(R_n=P_k\), \(q_1=0\), and \(q_n=1\) for \(n\geq2\), with \(H_{n,1}=kk\Pi_{n-2,k}\) and \(\varphi_{n,1}(kkw)=(k-1)(k-1)w\). This identifies \(G_n\) with \(\Pi_{n,k}\).

Munarini graphs provide a particularly close comparison with generalized Pell graphs. They use exactly the same set \(\mathcal F_{n,k}\) of strings, but the adjacency relation is different. Mollard introduced these graphs in \cite{M2026}. For \(k\geq2\), the graph \(M_{n,k}\) has vertex set \(\mathcal F_{n,k}\), and two vertices are adjacent when one can be obtained from the other by replacing a symbol \(0\) by a symbol \(i\) or conversely, for some \(1\leq i\leq k-1\), or by replacing a factor \(00\) by \(kk\) or conversely, provided that the resulting word is a generalized Pell string.

The case \(k=2\) gives the Pell graph. For general \(k\), the following minimum degree formula shows that the same degree value as for generalized Pell graphs persists despite the change in adjacency.

\begin{proposition}\label{lem:munarini}
For every \(n\geq1\) and \(k\geq2\), \(\delta(M_{n,k})=\left\lceil\frac{n}{2}\right\rceil\).
\end{proposition}

\begin{proof}
Recall that every generalized Pell string has a unique decomposition into the primitive blocks \(0,1,\ldots,k-1,kk\). Let \(w\in\mathcal F_{n,k}\), and suppose that its decomposition contains \(p\) blocks of type \(kk\). Since each such block has length two and every other block has length one, the total number of primitive blocks is \(n-p\).

For each block of length one, choose one legal move: replace \(0\) by \(1\), or replace \(i\) by \(0\) when \(1\leq i\leq k-1\). For each block \(kk\), replace it by \(00\). These operations produce valid generalized Pell strings and hence neighbors of \(w\) in \(M_{n,k}\). The resulting neighbors are pairwise distinct, since the block on which the operation is performed can be recovered from the position where the new string differs from \(w\). Thus \(\deg_{M_{n,k}}(w)\geq n-p\). Since \(p\leq\left\lfloor\frac{n}{2}\right\rfloor\), we obtain \(n-p\geq n-\left\lfloor\frac{n}{2}\right\rfloor=\left\lceil\frac{n}{2}\right\rceil\). Therefore, \(\delta(M_{n,k})\geq\left\lceil\frac{n}{2}\right\rceil\).

For \(n=2m\), consider \(w=k^{2m}\). No move that changes a single letter is possible at a position occupied by \(k\), so every neighbor is obtained by replacing a block \(kk\) by \(00\). Such a replacement preserves the defining condition only when the chosen pair is one of the \(m\) pairwise disjoint pairs \((1,2),(3,4),\ldots,(2m-1,2m)\). Hence \(\deg_{M_{2m,k}}(k^{2m})=m=\left\lceil\frac{2m}{2}\right\rceil\).

For \(n=2m+1\), take \(w=k^{2m}1\). The only possible replacements within the initial run \(k^{2m}\) are the \(m\) replacements on the pairwise disjoint pairs \(kk\to00\). The final symbol \(1\) can also be changed to \(0\), and no other move is legal. Therefore, \(\deg_{M_{2m+1,k}}(k^{2m}1)=m+1=\left\lceil\frac{2m+1}{2}\right\rceil\). The lower bound is attained in both parities, proving the assertion.
\end{proof}

The partition \eqref{eq:decomp} also describes the recursive structure of Munarini graphs. Under the Munarini adjacency rule, the \(k\) prefix copies induce \(S_{k-1}\square M_{n-1,k}\), where \(S_{k-1}=K_{1,k-1}\) is the star with center \(0\), and the remaining part is the guest \(kkM_{n-2,k}\). The matching edges are \([kkw,00w]\) for \(w\in\mathcal F_{n-2,k}\). Thus, in \eqref{eq:recursiveconstruction}, we take \(R_n=S_{k-1}\), \(q_1=0\), and \(q_n=1\) for \(n\geq2\), with \(H_{n,1}=kkM_{n-2,k}\) and \(\varphi_{n,1}(kkw)=00w\). Hence, \(G_n\cong M_{n,k}\).

Unlike Munarini graphs, which retain the generalized Pell string set, metallic cubes are defined by a different set of primitive blocks. Nevertheless, for each \(a\geq2\), the metallic cube \(\Pi_n^a\) has the same order and size as \(\Pi_{n,a}\). Do\v{s}li\'c and Podrug introduced metallic cubes in \cite{DP2024}. Let \(S^a\) be the free monoid generated by the primitive blocks \(0,1,\ldots,a-1,0a\). Equivalently, a word in \(S^a\) is a word over \(\{0,1,\ldots,a\}\) in which the symbol \(a\) can occur only as the second symbol of a block \(0a\). If \(\mathcal S_n^a\) denotes the set of words of length \(n\), then \(\mathcal S_0^a=\{\varepsilon\}\), \(\mathcal S_1^a=\{0,1,\ldots,a-1\}\), and the decomposition for \(n\geq2\) is
\begin{equation}\label{eq:mdecom}
  \mathcal S_{n}^{a}
  =\dot\bigcup_{j=0}^{a-1}j\mathcal S_{n-1}^{a}
   \;\dot\cup\;
   0a\mathcal S_{n-2}^{a}.
\end{equation}
Thus, if \(s_n^a=|\mathcal S_n^a|\), then \(s_0^a=1\), \(s_1^a=a\), and \(s_n^a=a s_{n-1}^a+s_{n-2}^a\) for \(n\geq2\). The metallic cube \(\Pi_n^a\) has vertex set \(\mathcal S_n^a\). Two vertices \(x=x_1x_2\cdots x_n\) and \(y=y_1y_2\cdots y_n\) are adjacent if one can be obtained from the other by increasing or decreasing one symbol by one, provided that the resulting word still belongs to \(\mathcal S_n^a\).

Do\v{s}li\'c and Podrug \cite{DP2024} determined the degree distribution of metallic cubes. In particular, it gives the following minimum degree formula.

\begin{proposition}[\cite{DP2024}]\label{prop:metallic}
For every \(n\geq1\) and \(a\geq2\), \(\delta(\Pi_n^a)=\left\lceil\frac{n}{2}\right\rceil\).
\end{proposition}

The decomposition \eqref{eq:mdecom} has the same recursive form as the generalized Pell decomposition: the first \(a\) classes induce the host graph \(P_a\square\Pi_{n-1}^a\), and the last class induces a guest copy \(0a\Pi_{n-2}^a\). The matching edges are \([0aw,0(a-1)w]\) for \(w\in\mathcal S_{n-2}^a\). Accordingly, in \eqref{eq:recursiveconstruction}, we take \(G_0=K_1\), \(R_n=P_a\), \(q_1=0\), and \(q_n=1\) for \(n\geq2\), with \(H_{n,1}=0a\Pi_{n-2}^a\) and \(\varphi_{n,1}(0aw)=0(a-1)w\). This gives \(G_n\cong\Pi_n^a\).

Podrug extended metallic cubes to Horadam cubes by allowing \(b\) possible types of length-two primitive blocks \cite{P2025}. The case \(b=1\) recovers the metallic cubes. Fix positive integers \(a\) and \(b\), and let \(S^{a,b}\) be the free monoid generated by the primitive blocks \(0,1,\ldots,a-1,0a,0(a+1),\ldots,0(a+b-1)\). Equivalently, a word in \(S^{a,b}\) is a word over \(\{0,1,\ldots,a+b-1\}\) in which each symbol in \(\{a,a+1,\ldots,a+b-1\}\) can occur only immediately after a \(0\). Let \(\mathcal S_n^{a,b}\) be the set of words in \(S^{a,b}\) of length \(n\). Then \(\mathcal S_0^{a,b}=\{\varepsilon\}\), \(\mathcal S_1^{a,b}=\{0,1,\ldots,a-1\}\), and, for \(n\geq2\),
\begin{equation}\label{eq:hdecom}
  \mathcal S_n^{a,b}
  =\dot\bigcup_{i=0}^{a-1}i\mathcal S_{n-1}^{a,b}
  \;\dot\cup\;
  \dot\bigcup_{j=0}^{b-1}0(a+j)\mathcal S_{n-2}^{a,b}.
\end{equation}
Therefore, their orders satisfy \(s_0^{a,b}=1\), \(s_1^{a,b}=a\), and \(s_n^{a,b}=a s_{n-1}^{a,b}+b s_{n-2}^{a,b}\) for \(n\geq2\).

The Horadam cube \(\Pi_n^{a,b}\) has vertex set \(\mathcal S_n^{a,b}\). Two vertices \(x=x_1x_2\cdots x_n\) and \(y=y_1y_2\cdots y_n\) are adjacent if one can be obtained from the other by increasing or decreasing one symbol by one, provided that the resulting word still belongs to \(\mathcal S_n^{a,b}\). In particular, \(\Pi_n^{a,1}\cong\Pi_n^a\), while \(\Pi_n^{1,1}\cong\Gamma_{n-1}\) for \(n\geq1\).

Podrug \cite{P2025} determined the degree distribution of Horadam cubes. For \(a\geq2\), the numbers \(\Delta_{n,j}\) of vertices of degree \(j\) satisfy the following recurrence.

\begin{proposition}[\cite{P2025}]\label{prop:horadam}
For \(n\geq2\) and \(a\geq2\),
\begin{equation}\label{eq:hdegree}
\Delta_{n,j}
=
2\Delta_{n-1,j-1}
+(a-2)\Delta_{n-1,j-2}
+\Delta_{n-2,j-1}
+(b-2)\Delta_{n-2,j-2}
+\Delta_{n-2,j-3},
\end{equation}
where \(\Delta_{0,0}=1\), \(\Delta_{1,1}=2\), and \(\Delta_{1,2}=a-2\).
\end{proposition}

The recurrence, together with the minimum degree formula for metallic cubes, yields the following result for all \(b\geq1\).

\begin{corollary}\label{prop:horadammin}
For every \(n\geq0\), \(a\geq2\), and \(b\geq1\), \(\delta(\Pi_n^{a,b})=\left\lceil\frac{n}{2}\right\rceil\).
\end{corollary}

\begin{proof}
For \(n=0\), the graph \(\Pi_0^{a,b}\) is \(K_1\), so the assertion holds. If \(b=1\), then \(\Pi_n^{a,1}\cong\Pi_n^a\), and Proposition~\ref{prop:metallic} applies. Assume \(b\geq2\). For \(n\geq0\), put \(d_n=\min\{j:\Delta_{n,j}>0\}=\delta(\Pi_n^{a,b})\). Since \(a,b\geq2\), all coefficients in \eqref{eq:hdegree} are nonnegative. The terms \(2\Delta_{n-1,j-1}\) and \(\Delta_{n-2,j-1}\) show that degrees \(d_{n-1}+1\) and \(d_{n-2}+1\) occur in \(\Pi_n^{a,b}\), while the remaining terms correspond to degrees at least \(d_{n-1}+2\), \(d_{n-2}+2\), or \(d_{n-2}+3\). Hence \(d_n=\min\{d_{n-1}+1,d_{n-2}+1\}\).

The initial values give \(d_0=0\) and \(d_1=1\). Induction now yields
\[
d_n=\min\left\{\left\lceil\frac{n-1}{2}\right\rceil+1,\left\lceil\frac{n-2}{2}\right\rceil+1\right\}=\left\lceil\frac{n}{2}\right\rceil
\]
for every \(n\geq2\). Therefore, \(\delta(\Pi_n^{a,b})=\left\lceil\frac{n}{2}\right\rceil\).
\end{proof}

The decomposition \eqref{eq:hdecom} also gives the canonical recursive structure of Horadam cubes. The first \(a\) prefix classes induce \(P_a\square\Pi_{n-1}^{a,b}\), and each of the remaining \(b\) classes induces a copy of \(\Pi_{n-2}^{a,b}\). The edges joining these parts are \([0aw,0(a-1)w]\) for \(w\in\mathcal S_{n-2}^{a,b}\); consecutive guest copies are joined by the matching edges \([0(a+j)w,0(a+j+1)w]\) for \(0\leq j\leq b-2\). Thus, the recursive construction has \(G_0=K_1\), \(R_n=P_a\), \(q_1=0\), and \(q_n=b\) for \(n\geq2\). Its \(j\)th guest is \(H_{n,j}=0(a+j-1)\Pi_{n-2}^{a,b}\), and the matching injections are given by \(\varphi_{n,1}(0aw)=0(a-1)w\) and \(\varphi_{n,j}(0(a+j-1)w)=0(a+j-2)w\) for \(2\leq j\leq b\). Hence, \(G_n\cong\Pi_n^{a,b}\), with every guest graph isomorphic to \(\Pi_{n-2}^{a,b}\).

\begin{proof}[\textbf{Proof of Theorem~\ref{thm:intro-connectivity}}]
Fix one of the four families and denote its graph of index \(n\) by \(G_n\). The recursive descriptions above show that \(G_0=K_1\) and \(q_1=0\). The host factor \(R_n\) is \(P_k\) for generalized Pell graphs, \(S_{k-1}\) for Munarini graphs, and \(P_a\) for metallic and Horadam cubes. Since each of these graphs is connected and has at least two vertices, \(\kappa(R_n)=1\) for every \(n\geq1\). In particular, \(G_1\cong R_1\) and \(\delta(G_1)=1\).

For every \(n\geq2\), we have \(q_n\geq1\) and \(H_{n,j}\cong G_{n-2}\) for all \(1\leq j\leq q_n\). By Propositions~\ref{prop:gp}, \ref{lem:munarini}, and \ref{prop:metallic}, and Corollary~\ref{prop:horadammin}, the minimum degree of each of the four families is \(\delta(G_m)=\left\lceil\frac{m}{2}\right\rceil\) for \(m\geq1\). Since \(G_0=K_1\), this formula also holds for \(m=0\). Thus,
\[
d_n=\min_{1\leq j\leq q_n}
\bigl(\delta(H_{n,j})+1\bigr)
=\delta(G_{n-2})+1
=\left\lceil\frac{n}{2}\right\rceil
\]
for every \(n\geq2\).

Since \(G_0=K_1\) and \(q_1=0\), we have \(L_0=0\) and \(L_1=1\). By the recurrence established in the proof of Theorem~\ref{thm:recursive}, \(L_n=\min\left\{L_{n-1}+1, \left\lceil\frac{n}{2}\right\rceil\right\}\) for every \(n\geq2\). Induction on \(n\) gives \(L_n=\left\lceil\frac{n}{2}\right\rceil\). Thus, Theorem~\ref{thm:recursive} yields
\[
\left\lceil\frac{n}{2}\right\rceil
=L_n\leq\kappa(G_n)\leq\lambda(G_n)
\leq\delta(G_n)
=\left\lceil\frac{n}{2}\right\rceil.
\]
Therefore, \(\kappa(G_n)=\lambda(G_n)=\delta(G_n)=\left\lceil\frac{n}{2}\right\rceil\) for every \(n\geq1\).
\end{proof}

The restriction \(a\geq2\) for metallic cubes in Theorem~\ref{thm:intro-connectivity} is necessary. When \(a=1\), we have \(\Pi_n^1\cong\Gamma_{n-1}\) \cite{DP2024}. By the known minimum degree formula for Fibonacci cubes \cite{KMP2011}, \(\delta(\Pi_n^1)=\delta(\Gamma_{n-1})=\left\lfloor\frac{n+1}{3}\right\rfloor\). Hence, the formula \(\delta(\Pi_n^a)=\left\lceil\frac{n}{2}\right\rceil\) does not extend to \(a=1\). Moreover, \(\kappa(P_1)=0\), so the preceding argument based on \(\kappa(R_n)=1\) does not apply.

Horadam cubes with \(a=1\) also behave differently. In particular, \(\Pi_1^{1,b}\cong K_1\), and their degree distribution is governed by a different recurrence \cite{P2025}. Since \(P_1\square\Pi_{n-1}^{1,b}\cong\Pi_{n-1}^{1,b}\) and \(\kappa(P_1)=0\), the Cartesian product step provides no increase in the connectivity lower bound from Lemma~\ref{lem:product}. Although Theorem~\ref{thm:recursive} remains applicable, the preceding specialization of its recurrence does not hold.

For Munarini graphs, Mollard \cite{M2026} proved that \(M_{n,1}\cong\Gamma_{n-1}\). In particular, \(M_{1,1}\cong K_1\), so the connectivity formula in Theorem~\ref{thm:intro-connectivity} does not extend to \(k=1\). Moreover, \(\kappa(S_0)=\kappa(K_1)=0\), and hence the preceding argument does not apply to this case either.

\section{Concluding remarks}

We characterized the Hamiltonian generalized Pell graphs and proved that, for \(k\geq2\) and \(n>2\), the graph \(\Pi_{n,k}\) is Hamiltonian if and only if its order \(F_{n+1,k}\) is even. We also developed a unified approach to vertex and edge connectivity based on asymmetric matched sums. General connectivity bounds for this construction yielded the exact vertex and edge connectivity of generalized Pell graphs, Munarini graphs, metallic cubes, and Horadam cubes. For each of these families, both connectivity parameters equal the minimum degree \(\left\lceil\frac{n}{2}\right\rceil\), where \(n\geq1\), with \(k\geq2\) for generalized Pell and Munarini graphs, \(a\geq2\) for metallic cubes, and \(a\geq2\), \(b\geq1\) for Horadam cubes.

The relationship between Fibonacci and Lucas cubes suggests a broader direction for studying connectivity. In the classical case, Lucas cubes impose the Fibonacci word restriction cyclically, and both families admit decompositions into smaller Fibonacci cubes joined by a matching; their vertex and edge connectivity were determined in \cite{AKLR2015}. The correspondence between linear and cyclic word restrictions also appears in generalized Fibonacci and Lucas cubes defined by forbidden words \cite{AKLR2015}, Fibonacci and Lucas \(p\)-cubes \cite{WY2022}, metallic and metallic--Lucas cubes \cite{DP2024,DPT2026}, and Horadam and Horadam--Lucas cubes \cite{P2025,TPI2024}. These examples suggest studying the connectivity of further cyclic analogues of Fibonacci cubes and related graph families.

These correspondences motivate extending the present connectivity approach to Lucas cubes and related cyclic graph families. Since the cyclic restriction can change the recursive pieces and the matchings between them, a key question is whether these cyclic counterparts admit recursive decompositions suitable for our asymmetric matched sum method, and under what structural conditions the resulting connectivity bounds are sharp.

\section{Declaration of competing interest}
The authors declare that they have no known competing financial interests or personal relationships that could have appeared to influence the work reported in this paper.

\section{Data availability}
No data was used for the research described in the article.

\section{Acknowledgments}
This work was partially supported by the National Natural Science Foundation of China (No. 12671410).

\end{CJK}
\end{document}